\documentclass[11pt]{amsart}
\usepackage{enumitem}
\usepackage{xcolor}
\usepackage{graphicx}
\usepackage{enumitem}
\usepackage[english]{babel}
\usepackage{microtype}          
\usepackage{mathtools}          
\usepackage{amsthm,amssymb}
\usepackage{hyperref}
\usepackage{comment}
\usepackage{geometry}
\usepackage{url}

\newtheorem{theorem}{Theorem}[section]
\newtheorem{lemma}[theorem]{Lemma}
\newtheorem{corollary}[theorem]{Corollary}
\newtheorem{proposition}[theorem]{Proposition}

\newtheorem{remark}[theorem]{Remark}
\newtheorem{fact}[theorem]{Fact}
\newtheorem{convention}[theorem]{Convention}
\theoremstyle{definition}
\newtheorem{definition}[theorem]{Definition}
\newtheorem{example}[theorem]{Example}
\newtheorem{question}[theorem]{Question}

\numberwithin{equation}{section}

\newcommand{\Fq}{\mathbb{F}_q}

\newcommand{\N}{\mathbb{N}}

\newcommand{\Ut}{\mathrm{Ut}}
\newcommand{\Lt}{\mathrm{Lt}}
\newcommand{\TR}{\mathcal{TR}}
\newcommand{\DU}{\mathcal{DU}}

\newcommand{\SF}{\mathcal{SF}}
\newcommand{\SP}{\mathcal{SP}}
\newcommand{\SU}{\mathcal{SU}}

\newcommand{\Nul}[2]{N_{#1}(#2)}        
\newcommand{\NulR}[1]{N_R(#1)}          
\newcommand{\Nulk}[3]{N^{(#1)}_{#2}(#3)}

\newcommand{\Di}{\operatorname{Di}}     

\title{Scalar Polynomial Functions of Triangular Matrices over Finite Fields}

\author {AMR ALi ABDULKADER AL-MAKTRY $^{*}$AND 
G\"{U}L\.{I}ZAR G\"{U}NAY$^{\dagger}$}
\address{Graz University of Technology, Rechbauerstraße 12, 8010 Graz, Austria}
\email{almaktry@math.tugraz.at}
\email{gunaymert@math.tugraz.at}

\thanks{This research was funded in whole or in part by the Austrian Science Fund (FWF) [10.55776/P35788]  $^{*}$   and [10.55776/ESP4162324] $^{\dagger}$. For open access purposes, the authors have applied a CC BY public copyright license to any author-accepted manuscript version arising from this submission.}



\begin{document}

\begin{abstract}
We investigate scalar polynomial functions on the ring $\Ut_n(\Fq)$ of
upper triangular $n \times n$ matrices over a finite field $\Fq$.
In the one variable case, we determine the null ideal
$\Nul{\Fq}{\Ut_n(\Fq)}$, we count scalar polynomial functions, the scalar permutation polynomials, and the scalar unit-valued polynomial functions on $\Ut_n(\Fq)$. A polynomial permutes $\Ut_n(\Fq)$, $n\geq 2$, if and only if it permutes $\Fq$ and its derivative has no zero in $\Fq$. The proportions of scalar polynomial permutations and scalar unit-valued polynomial functions in the set of scalar polynomial functions are independent of $n$. In the multivariate case, we show that the null ideal $\Nulk{k}{\Fq}{\Ut_n(\Fq)}$ in $k$ variables equals the $n$-th power of the ideal $(x_1^q-x_1,\ldots,x_k^q-x_k)$ of $\Fq^k$. Furthermore, we canonically  represent  scalar polynomial functions in $k$ variables and find their numbers explicitly.

\end{abstract}

\maketitle


\section{Introduction}

Let $\Fq$ be a finite field of order $q = p^h$, where $p$ is prime, and let $\Ut_n(\Fq)$ denote the ring of upper triangular $n \times n$ matrices over $\Fq$. A polynomial $f \in \Fq[x]$ induces, by substitution, a function $[f] \colon \Ut_n(\Fq) \to \Ut_n(\Fq)$ defined by $[f](A) = f(A)$ for every $A \in \Ut_n(\Fq)$; any such function is called a \emph{scalar
polynomial function}. In particular, if $[f]$ is a bijection, we call $[f]$ a \emph{scalar polynomial permutation} and $f$ a \emph{scalar permutation polynomial} on $\Ut_n(\Fq)$. Also, when $[f]$ maps $\Ut_n(\Fq)$  to its group of units, we call $[f]$ a \emph{scalar unit-valued polynomial  function} and $f$ a \emph{scalar unit-valued  polynomial} on $\Ut_n(\Fq)$.

The results on scalar polynomial functions on full matrix rings go back to Brawley, Carlitz, and Levine~\cite{Brawscal}, who determined the null ideal $\Nul{\Fq}{M_n(\Fq)}$, described scalar polynomial functions on $M_n(\Fq)$, and characterized the scalar permutation polynomials on $M_n(\Fq)$. Brawley~\cite{BRAWLEY1976147} subsequently counted the scalar polynomial permutations on $M_n(\Fq)$, and Brawley~\cite{BRAWLEY197693} characterized those polynomials over a finite commutative ring that induce permutations on the corresponding matrix ring.  
Brawley and Schnibben~\cite{Peralgebraic} studied polynomials that permute the matrices over an arbitrary field.
Permutation polynomials on matrices were investigated by James and Lidl~\cite{JamesLidl1987PermutationMatrices}, and symmetric matrices over finite fields were later studied by Teitloff~\cite{TEITLOFF1999233}.

Polynomial functions generated by one variable are considered in these papers, and none of them studies unit-valued polynomial functions. In the present paper, we consider scalar multivariate polynomial functions and  characterize scalar  unit-valued polynomial functions. It is worth mentioning here that the restrictions of unit-valued polynomial functions appear implicitly in~\cite{BRAWLEY19921} when Brawley and Mullen characterized and enumerated scalar polynomial functions  of the general linear group $\mathrm{GL}_n(\Fq)$.  In fact, the restriction to $\mathrm{GL}_n(\Fq)$ of a scalar unit-valued polynomial function  of the algebra $M_n(\Fq)$ defines a polynomial function  of $\mathrm{GL}_n(\Fq)$ (but not vise versa).  

Beyond permutation polynomials, it is natural to consider scalar polynomials that map a subset $B$, which can be a singleton, of an algebra of matrices over a commutative ring $R$. Such polynomials are called null polynomials on $B$, and they always form an ideal of the polynomial ring $R[x]$. Null polynomials are extremely interesting powerful tools in characterizing integer-valued rings of non-commutative algebras (for example ~\cite{Wernerki}).
Because of this, several works investigated mainly null ideals on subsets of algebra matrices over  commutative rings. For example, 
null ideals of   matrices have been investigated by Brown~\cite{Brown}  over commutative rings, and by Rissner~\cite{Rissner2016} over residue class rings of principal ideal domains.

We emphasize here that every reference in the previous paragraphs considers only scalar polynomials or scalar polynomial functions, rather than polynomials with matrix coefficients or their induced polynomial functions. In fact, a scalar polynomial is nothing more than a polynomial with coefficients in the center of the algebra under consideration. However, some works studied matrix coefficients polynomial functions and matrix coefficients null polynomials. For instance, Brawley in~\cite{BrawleyRight} considered  matrix coefficient polynomial functions on matrix algebras over finite fields, and in~\cite{frischpolytri}, Frisch studied polynomial functions on upper triangular matrix algebras over commutative rings, relating polynomial functions with matrix coefficients to those with scalar coefficients. Also, null ideals (with respect to matrix coefficients) were studied by Werner~\cite{WernerSubsets} and Swartz and Werner~\cite{SwartzWerner} over fields.
In addition, some others investigated polynomial functions  ~\cite{chainpch,With-deken} and null polynomials~\cite{NWer,WernerFinite} on finite non-commutative rings ~  without requiring the coefficients to be in the center.

In the commutative setting, the theory of polynomial functions on several classes of finite rings has been extensively studied. For instance, on residue class rings of integers by Kempner~\cite{Residue}, on finite commutative principal ideal rings by Nechaev~\cite{Necha}, and on dual numbers over residue class rings of integers were studied by El-ezeh, Al-Maktry, and Frisch~\cite{Haki}. Also, different problems have been addressed. The classical theorem of N\"{o}bauer~\cite{Nopercon}  characterizes permutation polynomials over finite commutative local rings. The group-theoretic structure of polynomial permutations on $\mathbb{Z}_{p^n}$ was investigated by N\"{o}bauer~\cite{per1} and later extended to finite commutative local rings with maximal ideals of nilpotency $2$ by Frisch~\cite{suit}. Then, more recently, to every finite commutative local ring by G\"{o}rcs\"{o}s, Horv\'{a}th, and M\'{e}sz\'{a}ros~\cite{Gabor}. The proportion of polynomial permutations in the set of polynomial functions was obtained over finite commutative principal ideal rings by Nechaev~\cite{Necha}, and later  Jiang~\cite{ratio} obtained the same relation for finite commutative local rings. Al-Maktry~\cite{hakiunit} studied the group of unit-valued polynomial functions over a finite commutative ring $R$ and its relation with the group of scalar polynomial permutations on $R[x]/(x^2)$. Later in~\cite{Hakimon}, he obtained the proportion of unit-valued polynomial functions in the set of polynomial functions over a finite local commutative ring $R$. 

Researchers have studied scalar polynomial functions over rings that are either full matrix rings or commutative rings so far. In~\cite{frischpolytri}, Frisch considers the polynomial functions on upper triangular matrices over commutative rings induced by polynomials whose coefficients are upper triangular matrices, and their relation  with the ring of integer-valued polynomials on upper  triangular matrices. In that work, Frisch used scalar polynomial functions to characterize the matrix coefficients polynomial functions. However, this work does not consider the classical problems previously mentioned (like counting, characterizing permutation polynomials, etc). To our knowledge, scalar polynomial functions on $\Ut_n(\Fq)$ for arbitrary $n \geq 2$, have not been studied before.

The ring $\Ut_n(\Fq)$ of the upper triangular matrices is non-commutative for $n \geq 2$, but its scalar polynomial functions behave in many ways like polynomial functions on a finite local commutative ring with residue field $\Fq$. Indeed, the criteria for permutation polynomials and for unit-valued polynomials are the same as for such rings, and the proportions of permutations and of unit-valued functions do not depend on $n$. They are equal to the proportions found in~\cite{ratio,Hakimon} for finite local rings (compare Theorem~\ref{ratioper}-(2) and Theorem~\ref{unitq}  with~\cite[Theorem~1.4-(v)]{ratio} and~\cite[Theorem~4.17]{Hakimon}, respectively). 

In this paper, we mainly investigate scalar polynomial functions on upper triangular matrices over finite fields; similar results that involve infinite fields are discussed in some occasions. Also, some of the ideas are derived for scalar polynomial functions on an arbitrary algebra $A$ over a commutative ring $R$ (see Section~\ref{sec:prelim} and Section~\ref{sec:multi-closed}).
Our main tool is the generalized dual numbers ring $\DU_n(\Fq)=\Fq[t]/(t^n)$ in which most of our earlier investigation is carried out. In fact, most of the main results involving $\Ut_n(\Fq)$ have been first proved for $\DU_n(\Fq)$. The secret beyond our choice is that $\DU_n(\Fq)$ is embedded in $\Ut_n(\Fq)$ as the centralizer of the nilpotent Jordan block $J_n$, and hence as a maximal commutative subring of $\Ut_n(\Fq)$ (Proposition~\ref{dualistr} and Remark~\ref{centeralizer}). Furthermore, the null ideal consisting of scalar null polynomials on $\DU_n(\Fq)$ equals that of $\Ut_n(\Fq)$ for every $n\ge 1$, and the analogous equality is still valid in the multivariate case for a large class of upper triangular matrices over finite fields.
 
Our investigation proceeds by first determining the null ideal $\Nul{\Fq}{\Ut_n(\Fq)}$, which controls canonical representations of scalar polynomial functions, and then using these representations to   count scalar polynomial functions, and scalar polynomial permutations. 
Namely, we show that in the one variable case the null ideal $\Nul{\Fq}{\Ut_n(\Fq)} = ((x^q - x)^n)$
(Theorem~\ref{monicnull}), and that $\DU_n(\Fq)$ has the same null ideal (Corollary~\ref{duallikeupper}). We deduce that every scalar polynomial function on $\Ut_n(\Fq)$ is represented uniquely by a polynomial of degree at most $nq - 1$; in particular, the total number of scalar polynomial functions is $q^{nq}$ (Theorem~\ref{canonicrep}).  
 After that, we
characterize scalar permutation polynomials on $\Ut_n(\Fq)$; a polynomial $f \in \Fq[x]$ is a scalar permutation polynomial if and only if $f$ permutes $\Fq$ and $f'(a) \neq 0$ for every $a \in \Fq$
(Theorem~\ref{th:PermEquiv}), independently of $n$. We also count them and their proportion among all scalar polynomial functions equals $q!\,(q-1)^{q}/q^{2q}$, again independent of $n$ (Theorem~\ref{ratioper}). 


We also consider the evaluation of scalar polynomials on subsets of the algebra $M_n(\Fq)$ with the property of being closed with respect to polynomial evaluation, where a subset $B$ of an algebra $A$ over
a commutative ring $R$ is closed with respect to polynomial evaluation whenever $f(b)\in B$ for every $b\in B$ and every $f\in R[x]$. These subsets are of great interest as the definitions of scalar polynomial functions, scalar null polynomials, etc. carry over to those sets. Further, whenever we have two closed subsets 
with equal null ideals, we have two isomorphic structures of scalar polynomial functions~(Fact~\ref{constwithNull} and Corollary~\ref{equivperpol}). As examples, we will see that the set of triangulizable matrices $\TR_n(\Fq)$,   the algebra of lower triangular matrices $\Lt_n(\Fq)$, and the set
$\Ut_n(\Fq)\cup\Lt_n(\Fq)$ are closed subsets of $M_n(\Fq)$ whose null ideals are equal to $((x^q - x)^n)$ (Section~\ref{sec:onevariable}). Consequently, 
we find that the structures of the scalar polynomial functions  on $\Ut_n(\Fq),\DU_n(\Fq), \TR_n(\Fq)$, etc. are isomorphic (see, for example, Theorem~\ref{trisotr} and Remark~\ref{uperisolower}), so all subsequent one-variable results for $\Ut_n(\Fq)$ hold for $\TR_n(\Fq)$, etc. as well (see also, Theorem~\ref{th:PermEquiv} and Proposition~\ref{prop:unit-tr-onevar}). 

Unlike the case of one variable, the multivariate case has some further difficulties and differences.  For example, evaluation in the multivariate case depends on the order of the variables in the monomials of  a given polynomial, so  we fix  Convention~\ref{convforsub} for it in  Section~\ref{sec:multi-closed}. Also, closed subsets with respect to one-variable  polynomial evaluation need not be  closed subsets with respect to scalar multivariate polynomial evaluation. In fact, closed subsets with respect to scalar multivariate polynomial evaluation are just subalgebras and nothing more. For example, the set $\TR_n(\Fq)$ is not  closed under multivariate polynomial evaluations. Another  issue  is that unlike the case of two variables, we do not  know whether the set of scalar multivariate null polynomials on an algebra over a commutative ring is an ideal (see  Theorem~\ref{twovariable:ideal}). However, for the algebra $\Ut_n(\Fq)$, we show that the set of scalar multivariate null polynomials $\Nulk{k}{\Fq}{\Ut_n(\Fq)}$ on $\Ut_n(\Fq)$ is an ideal. In addition, multiplication of scalar multivariate polynomial functions is not in general compatible with multiplication of polynomials. Indeed, take $f=x-y$, $g=x+y$ and set $h=fg=x^2-y^2$. Then, we have on $\Ut_n(\Fq)$ ($n\ge 2$),
\[h(E_{11},E_{12})=E_{11}\ne E_{11}+E_{12}=f(E_{11},E_{12})g(E_{11},E_{12}),\] where $E_{ij}$ is the elementary matrix with all  zero entries   except $1$ in position $(i,j)$. Never the less, we  manage in Proposition~\ref{relationwithqnull}  to  define a  multiplication on   scalar multivariate polynomial functions which preserves compatibility.

After fixing our terminology in the multivariate case,  then in Section~\ref{sec:multi}, we
 determine the multivariate null ideal $\Nulk{k}{\Fq}{\Ut_n(\Fq)}$, showing that it equals the $n$-th power of the vanishing ideal of $\Fq^k$ for $n \geq 1$ (Theorem~\ref{thm:ut-all-n}).
 For $k\ge 2$ it coincides with  the null ideal  of the generalized dual number ring $\DU_n(\Fq)$  if and only if $n\le q+1$ (Theorem~\ref{thm:multinull} and Proposition~\ref{prop:sharp}); consequently, for $n\le q+1$,  all multivariate results transfer between $\Ut_n(\Fq)$ and $\DU_n(\Fq)$ (Corollary~\ref{rem:null-coincide}). Furthermore, using a Gr\"{o}bner basis of this ideal, we obtain a canonical representation for  the scalar $k$-multivariate polynomial functions,  and derive the following counting formula of the set $\SF_k(\Ut_n(\Fq))$  of scalar $k$-multivariate polynomial functions on  $\Ut_n(\Fq)$:\[|\SF_k(\Ut_n(\Fq))| = q^{\,q^k\binom{k+n-1}{k}} \text{ (Theorem~\ref{cor:multicount})}.\]

 In Section~\ref{sec:unit} we show that, for a commutative local ring $R$, a multivariate polynomial  is unit-valued on $\Ut_n(R)$ if and only if it is unit-valued on $R$ (Theorem~\ref{equivunit}). Then, for a finite local ring $R$ with residue field $\Fq$, we prove that  the proportion of scalar multivariate unit-valued polynomial functions among all scalar multivariate polynomial functions equals $(q-1)^{q^k}/q^{q^k}$, independently of the matrix size $n$ (Theorem~\ref{uniratio}). This generalizes the result of Al-Maktry~\cite[Theorem~4.17]{Hakimon}. Furthermore, we show that scalar multivariate unit-valued polynomial functions are the units of $\SF_k(\Ut_n(\Fq))$ 
 with respect to the multiplication defined in Section~\ref{sec:multi-closed} (Corollary~\ref{invertibleisunitval}).

The paper is organized as follows. Section~\ref{sec:prelim} fixes notation for scalar polynomial functions on closed sets, develops some general ideas, and recalls the properties of generalized dual numbers rings. Section~\ref{sec:onevariable} develops the one variable case, the null ideal, the canonical representation and count. Section~\ref{sec:perm} is devoted to scalar permutation polynomials. Section~\ref{sec:multi-closed} discusses substitution in several variables and closed sets in arbitrary algebras. Section~\ref{sec:multi} studies the multivariate case, the null ideal in the multivariate case,the canonical representation, and the count of scalar $k$-multivariate polynomial functions on $\Ut_n(\Fq)$. Finally, Section~\ref{sec:unit} considers scalar multivariate unit-valued polynomial functions on $\Ut_n(\Fq)$.

\section{Preliminaries}\label{sec:prelim}
Throughout, all rings are assumed to have $1\ne 0$, and for a ring $R$ we use $R^\times$  to denote its group of units. We write $\mathbb{N}=\{0,1,2,\ldots\}$ for the set of nonnegative integers.

Let $R$ be a commutative ring, $A$ an $R$-algebra and $B$ a nonempty subset of $A$. We call $B$ a \emph{closed set with respect to polynomial evaluations} if $f(r)\in B$ for every $f\in R[x]$ and every $r\in B$. Applying the constant polynomials $f=1$ and $f=0$, one sees that $1_A,0\in B$; in particular $B\cap A^\times$ is nonempty.

For such a closed set $B$, a function $F\colon B\longrightarrow B$ is called a \emph{scalar polynomial function} if there exists $f=\sum\limits_{i=0}^{m}a_ix^i\in R[x]$ such that 
\[F(r)=f(r)=a_0 1_A +a_1r+\cdots+a_mr^m \quad\text{for every }  r\in B.\] In this case, we say that $f$ \emph{induces} (represents) $F$ and that $F$ is \emph{induced} (represented) by $f$. Furthermore, if $F$ is a permutation of $B$, we call $F$ a (\emph{scalar}) \emph{polynomial permutation} and $f$ a (\emph{scalar}) \emph{permutation polynomial} on $B$. If $F(r)\in A^\times$ for every $r\in B$, we call $F$ a (\emph{scalar}) \emph{unit-valued polynomial function} and $f$ a (\emph{scalar}) \emph{unit-valued polynomial} on $B$. 

We write $[f]_B$ for the scalar polynomial function on $B$ induced by $f$, or simply $[f]$ when $B$ is clear from the context. We use $\SF(B)$ and $\SP(B)$ to denote the set of all scalar polynomial functions and the set of all scalar polynomial permutations on $B$, respectively. When we want to emphasize the scalar rings, we write such as $\mathcal{SF}_R(B)$ and  $\mathcal{SP}_R(B)$. One checks directly that $\SF(B)$  is a commutative ring with respect to pointwise addition $+$ and multiplication $\cdot$, and a monoid with respect to the composition of functions $\circ$. These structures follow from the following equations, since $R$ is a commutative ring, 
\begin{equation}\label{prodishom}
    (fg)(a)=f(a)g(a)=g(a)f(a)=(gf)(a),
\end{equation}
and 
\begin{equation}\label{composcal}
    f\circ g(a)=f(g(a)) 
\end{equation}
for every $f,g\in R[x]$ and for every $a\in A$.

A (\emph{scalar}) \emph{null polynomial} on $B$ is a polynomial $f\in R[x]$ such that $f(a)=0$ for every $a\in B$. We use $\NulR{B}$ to denote the set of all such \emph{null polynomials} on $B$, that is,
\[\NulR{B}=\{f\in R[x]\colon f(a)=0 \text{ for every } a\in B\}.\]
By Equation~\eqref{prodishom}, it follows that
$\NulR{B}$ is an ideal of $R[x]$.
\begin{definition}~\label{defnullide}
Let $R$ be  a commutative ring, $A$ an $R$-algebra and $B\subseteq A$ a closed nonempty subset. We call the ideal $\NulR{B}$ the \emph{null ideal on} $B$.
\end{definition}
Two polynomials induce the same scalar polynomial function precisely when their difference is null; that is, $[f]_B=[g]_B$ if and only if $f-g\in\NulR{B}$. Using the null ideal $\NulR{B}$ one can therefore define an equivalence relation on $R[x]$ whose classes are the elements of $\SF(B)$. We make this clear in the following fact.

\begin{fact}\label{constwithNull}
Let $R$ be  a commutative ring, $A$ an $R$-algebra and $B$ a nonempty subset of $A$ which is closed with respect to polynomial evaluations. Then
\begin{enumerate}
    \item $(R[x]/\NulR{B},+,\cdot)\cong (\SF(B),+,\cdot)$;
    \item $(R[x]/\NulR{B},\circ)\cong (\SF(B),\circ)$.
\end{enumerate}
\end{fact}
\begin{proof}
    Define a map $\psi\colon R[x]\longrightarrow \SF(B)$, $f\mapsto F$, where $F$ is the polynomial function induced by $f$. It is evident that $\psi$ is surjective. To show that $\psi$ is additive, let $f_1\in R[x]$. Then $\psi(f_1)=F_1$. Now, if $\psi(f+f_1)=F_2$, then 
    \[F_2(r)=(f+f_1)(r)=f(r)+f_1(r)=F(r)+F_1(r) \text{ for every }r\in B.\]
    Thus, $\psi(f+f_1)=F +F_1=\psi(f)+\psi(f_1)$.
  Also, if  $\psi(ff_1)=F_3$, then by Equation~\eqref{prodishom},
  \[F_3(r)=(ff_1)(r)=f(r)f_1(r)=F(r)F_1(r)  \text{ for every }r\in B.\]
  Hence, $\psi(ff_1)=F F_1= \psi(f)\psi(f_1)$.
  Therefore, $\psi$ is a ring epimorphism.
  Thus, by the first isomorphism theorem of rings, \[(R[x]/\ker\psi,+,\cdot)\cong (\SF(B),+,\cdot).\]
  Now, clearly $\ker\psi=\NulR{B}$. This shows the first statement. For the second statement, it suffices to show that $\psi $ is a monoid homomorphism. So, if $\psi(f\circ f_1)=F_4$, then by Equation~\eqref{composcal},
  \[F_4(r)=f\circ f_1(r)=f(f_1(r))=F(F_1(r)) \text{ for every }r\in B.\]
  Thus, $F_4=F\circ F_1$ and hence $\psi(f\circ f_1)=\psi(f)\circ \psi(f_1)$.
\end{proof}
Throughout, we use $\SU(B)$ to denote the set of scalar unit-valued polynomial functions on $B$.

\begin{remark}\label{eqwhenfinit}
To distinguish the group $\SF(B)^\times$ of units of $\SF(B)$ with respect to pointwise multiplication from the group of units with respect to composition of functions, we use $(\SF(B),\circ)^\times$ to denote the last one.
It is not hard to see that
\begin{equation}\label{uniincl}
   \SF(B)^\times\subseteq \{F\in  \SF(B)\colon  F \text{ is unit-valued on }B\}=\SU(B),
\end{equation}
\begin{equation}\label{incunitper} 
   (\SF(B),\circ)^\times\subseteq \{F\in  \SF(B)\colon  F \text{ is a polynomial permutation on }B\}=\SP(B). 
\end{equation}
Furthermore, to have equality in the previous inclusions, it   suffices to have   $\SF(B)$ finite. Indeed, if $F\in\SU(B)$ and $FG=0$ for some $G\in\SF(B)$, then $F(b)G(b)=0$ with $F(b)\in A^\times$ for every $b\in B$, so $G(b)=0$ for every $b$. Thus $F$ is a non-zero divisor, and in a finite commutative ring every non-zero divisor is a unit, so $F\in\SF(B)^\times$. Also, if $G\in \SF(B)$ is a polynomial permutation, then, since $\SF(B)$ is finite, there exists $m$ such that $\underbrace{G\circ\cdots\circ G}_{ m\text{ terms} }$ is the identity function on $B$. Hence, $G\in (\SF(B),\circ)^\times$. This shows the other inclusion of~\eqref{incunitper}.

\end{remark}

\begin{corollary}\label{equivperpol}
Let $R$ be a commutative ring, let $A_1$ and $A_2$ be $R$-algebras, and let
$B_i\subseteq A_i$ be nonempty subsets closed with respect to polynomial
evaluations. Assume that $\NulR{B_1}=\NulR{B_2}$ and that $R[x]/\NulR{B_1}$ is
finite. Then\textup{:}
\begin{enumerate}
\item $(\SF(B_1),+,\cdot)\cong(\SF(B_2),+,\cdot)$;
\item $(\SF(B_1),\circ)\cong(\SF(B_2),\circ)$;
\item $\SF(B_1)^\times\cong\SF(B_2)^\times$;
\item $(\SF(B_1),\circ)^\times\cong(\SF(B_2),\circ)^\times$;
\item $\SP(B_1)\cong\SP(B_2)$;
\item for $f\in R[x]$, the following statements are equivalent\textup{:}
   \begin{enumerate}
       
       \item $[f]_{B_1}\in \SU(B_1)$;
       \item $[f]_{B_1}\in \SF(B_1)^\times$;
       \item $[f]_{B_2}\in \SU(B_2)$;
       \item $[f]_{B_2}\in \SF(B_2)^\times$;
   \end{enumerate}
\item for $g\in R[x]$, the following statements are equivalent\textup{:}
   \begin{enumerate}[label=(\roman*)]
      
       \item $[g]_{B_1}\in \SP(B_1)$;
       \item $[g]_{B_1}\in (\SF(B_1),\circ)^\times$;
       
       \item $[g]_{B_2}\in \SP(B_2)$;
       \item $[g]_{B_2}\in (\SF(B_2),\circ)^\times$.
   \end{enumerate}
\end{enumerate}
\end{corollary} 
\begin{proof}
By Fact~\ref{constwithNull},
\[
(\SF(B_1),+,\cdot)\cong (R[x]/\NulR{B_1},+,\cdot)\cong (\SF(B_2),+,\cdot),
\]
and similarly
\[
(\SF(B_1),\circ)\cong (R[x]/\NulR{B_1},\circ)\cong (\SF(B_2),\circ).
\]
This proves \textup{(1)} and \textup{(2)}. Statements \textup{(3)} and \textup{(4)} follow from
\textup{(1)}  and \textup{(2)}, respectively. 
Since $R[x]/\NulR{B_i}$ is finite,
$\SF(B_i)$  is finite for $i=1, 2$. Then, \textup{(5)} follows from \textup{(4)}  by Remark~\ref{eqwhenfinit}.
 
For \textup{(6)}, the equivalences \textup{(a)} $\equiv $ \textup{(b)} and
\textup{(c)} $\equiv$ \textup {(d)} follow from Remark~\ref{eqwhenfinit}. So, it remains to compare \textup{(b)} and \textup{(d)}. Then, by the proof of Fact~\ref{constwithNull} since $\NulR{B_1}=\NulR{B_2}$,  we have that
$[f]_{B_1}\in\SF(B_1)^{\times}$ iff
$f+\NulR{B_1}\in (R[x]/\NulR{B_1})^\times$ iff
$f+\NulR{B_2}\in (R[x]/\NulR{B_2})^\times$ iff
$[f]_{B_2}\in\SF(B_2)^{\times}$. 
For \textup{(7)}, the equivalences \textup{(i)} $\equiv$ \textup{(ii)} and
\textup{(iii)} $\equiv$ \textup{(iv)} follow from Remark~\ref{eqwhenfinit}. Then we show \textup{(ii)} $\equiv$ \textup{(iv)}.  By  the proof of Fact~\ref{constwithNull} since $\NulR{B_1}=\NulR{B_2}$,  we see that
$[g]_{B_1}\in(\SF(B_1),\circ)^\times$ iff $g+\NulR{B_1}\in (R[x]/\NulR{B_1},\circ)^\times$ iff
$ g+\NulR{B_2}\in (R[x]/\NulR{B_2},\circ)^\times$ iff
$[g]_{B_2}\in(\SF(B_2),\circ)^\times$. This ends the proof.
\end{proof}
It is worth mentioning here that a special case of Corollary~\ref{equivperpol}~(5) appears in \cite[Corollary~9]{Ashlock}.

\begin{remark}\label{infinitecase}
It is not hard to see that    assertions \textup{(1)--(4)} of Corollary~\ref{equivperpol} are still true in the general case without requiring the finiteness condition. But we see now that other statements do not hold in general. Take $R=B_1=\mathbb{R}$ the real numbers and $B_2=\mathbb{C}$ the complex numbers. Then  $\NulR{\mathbb{R}}=\NulR{\mathbb{C}}=\{0\}$. Therefore, by Fact~\ref{constwithNull}, $
(\SF_{\mathbb{R}}(\mathbb{R}),\circ)\cong (\mathbb{R}[x],\circ)\cong (\SF_{\mathbb{R}}(\mathbb{C}),\circ)$, and $(\SF_{\mathbb{R}}(\mathbb{R}),+,\cdot)\cong (\mathbb{R}[x],+,\cdot)\cong (\SF_{\mathbb{R}}(\mathbb{C}),+,\cdot)$.
Also, $\SF_{\mathbb{R}}(\mathbb{R})^\times \cong \mathbb{R}^\times \cong \SF_{\mathbb{R}}(\mathbb{C})^\times$. 

However, if we take $g=x^3$, then $[g]_{\mathbb{R}}\in \SP_{\mathbb{R}}(\mathbb{R})$, but $[g]_{\mathbb{C}}\notin \SP_{\mathbb{R}}(\mathbb{C})$, since, for instance,  equation $x^3=1$ has three distinct roots in $\mathbb{C}$. Thus, $\SP_{\mathbb{R}}(\mathbb{C})\not\cong \SP_{\mathbb{R}}(\mathbb{R})$.  Hence statement~(7) of Corollary~\ref{equivperpol} does not hold.

Furthermore, the polynomial $f=x^2+1$ is unit-valued on $\mathbb{R}$ but is not unit-valued on $\mathbb{C}$ (since $f(\pm i)=0$). Hence, statement~(6) of Corollary~\ref{equivperpol} does not hold as well. The reader may think that the finiteness condition in Corollary~\ref{equivperpol} is necessary. But this is not the case, and later we see that the statements of Corollary~\ref{equivperpol} are valid for some cases in the infinite case (see Remark~\ref{exforcor} and Remark ~\ref{unitforcor}).
\end{remark}

\subsection{Generalized dual numbers}\label{subsec:dual}
For a commutative ring $R$, the \emph{ring of dual numbers} is the quotient ring $R[x]/(x^2)$ whose elements have the form $a_0+a_1t$, where $a_0,a_1\in R$ and $t$ denote  $x+(x^2)$, so that $t^2=0$. More generally, for $n\ge 2$,
the \emph{ring of generalized dual numbers of order $n$ over $R$} is the quotient ring $R[x]/(x^n)$, where $t$ denotes $x+(x^n)$, so that $t^n=0$. 

Throughout this paper,  we use the notation $\DU_n(R)$ to denote this ring for every $n\ge 2$. Also, we set  $\DU_1(R)=R$.
Every element of
$\DU_n(R)$ has a unique representation
\[
a_0+a_1t+\cdots+a_{n-1}t^{n-1},\qquad a_0,\ldots,a_{n-1}\in R,
\]
and  therefore $\DU_n(R)$ is a free $R$-algebra with basis $\{1,t,\ldots,t^{n-1}\}$. In
particular, as a special case  $\DU_2(R)=R[x]/(x^2)$ is the classical ring of dual numbers.

In the following, we show that $\DU_n(R)$ is embedded as a subring of $\Ut_n(R)$. Before doing so, we need some facts. 

The following lemma can be proved  by induction.

\begin{lemma}\label{nJordan}
Let  $R$ be a commutative ring and $J_n=
\begin{pmatrix}
0 & 1        & 0        & \cdots & 0 \\
0       & 0  & 1        & \cdots & 0 \\
0       & 0        &0  & \ddots & \vdots \\
\vdots  & \vdots   & \ddots   & \ddots & 1 \\
0       & 0        & \cdots   & 0      & 0
\end{pmatrix}\in \Ut_n(R)$. Then
\begin{enumerate}
    \item  for $1\leq k<n$, \[
J_n^k = \begin{pmatrix}
0      & \cdots & 0      & 1      & 0      & \cdots & 0 \\
0      & \ddots &        & \ddots & \ddots &        & \vdots \\
\vdots &        & \ddots &        & \ddots & \ddots & 0 \\
0      & \cdots & 0      & \ddots &        & \ddots & 1 \\
0      & \cdots & 0      & 0      & \ddots &        & 0 \\
\vdots &        &        & \vdots &        & \ddots & \vdots \\
0      & \cdots & 0      & 0      & 0      & \cdots & 0
\end{pmatrix} \quad
\text{(1s on the $k$-th superdiagonal)};\]
    \item   $n$ is the smallest positive integer such that $J_n^n=0$.
\end{enumerate}
\end{lemma}


\begin{proposition}\label{dualistr}
Let $R$ be a commutative ring, $n\ge 1$ and $J_n$ the matrix defined in Lemma~\ref{nJordan}. Then the map \[\varphi \colon \DU_n(R)\longrightarrow \Ut_n(R),\; a_0+\sum\limits_{i=1}^{n-1}a_it^i\mapsto a_0I_n+\sum\limits_{i=1}^{n-1}a_iJ_n^i\] is an $R$-algebra embedding.
\end{proposition}
\begin{proof}
For $n=1$ we have $\DU_1(R)=R=\Ut_1(R)$ and $\varphi$ is the identity map, so the claim is trivial. Assume $n\ge 2$. Since $\DU_n(R)=R[t]/(t^n)$ is a free $R$-algebra with basis $\{1,t,\ldots,t^{n-1}\}$, the map $\varphi$ is one to one. Evidently, $\varphi(1)=I_n$. In addition, it is clear that $\varphi$ is additive. Also, it is not hard to see $\varphi(ra)=r\varphi(a)$ for every $r\in R$ and $a\in \DU_n(R)$.
So, it remains to show that $\varphi$ is multiplicative. Let $a_0,\ldots,a_{n-1}, b_0,\ldots,b_{n-1} \in R$.
Then, we have, with the help of Lemma~\ref{nJordan},
\begin{align*}
    \varphi\Bigl(\bigl(a_0+\sum\limits_{i=1}^{n-1}a_it^i\bigr)&\bigl(b_0+\sum\limits_{i=1}^{n-1}b_it^i\bigr)\Bigr)
=\varphi\Bigl(a_0b_0+\sum\limits_{0<i+j<n}a_ib_jt^{i+j}\Bigr)=a_0b_0I_n+\sum\limits_{0<i+j<n}a_ib_jJ_n^{i+j}\\
    &=\Bigl(a_0I_n+\sum\limits_{i=1}^{n-1}a_iJ_n^i\Bigr)\Bigl(b_0I_n+\sum\limits_{i=1}^{n-1}b_iJ_n^i\Bigr)=\varphi\Bigl(a_0+\sum\limits_{i=1}^{n-1}a_it^i\Bigr)\varphi\Bigl(b_0+\sum\limits_{i=1}^{n-1}b_it^i\Bigr). 
\end{align*}
Hence $\varphi$ is an $R$-algebra  embedding.
\end{proof}

\begin{remark}\label{unitsindual}
Let $a_0,\ldots,a_{n-1}\in R$ and $g\in R[x]$. Then we have:
\begin{enumerate}
    \item $a_0+\sum\limits_{i=1}^{n-1}a_it^i\in \DU_n(R)^\times$ if and only if $a_0\in R^\times$; 
    \item $g$ is a unit-valued polynomial on $\DU_n(R)$ if and only if $g$ is a unit-valued polynomial on $R$.
\end{enumerate}
To see (1): we have that 
$a_0+\sum\limits_{i=1}^{n-1}a_it^i\in \DU_n(R)^\times$ if and only if (by Proposition~\ref{dualistr}) the matrix  $a_0I_n+\sum\limits_{i=1}^{n-1}a_iJ_n^i$ is invertible if and only if $\det(a_0I_n+\sum\limits_{i=1}^{n-1}a_iJ_n^i)=a_0^n\in R^\times$ if and only if $a_0 \in R^\times$.

For  (2), first note that by expanding $g$ or using the Taylor expansion, 
we have for all $a_0,\ldots,a_{n-1}\in R$,
\[g\Bigl(a_0+\sum\limits_{i=1}^{n-1}a_it^i\Bigr)=g(a_0)+c _{(a_0,\ldots,a_{n-1})}, \text{ for some }c _{(a_0,\ldots,a_{n-1})}\in (t).\]
So, $g$ is unit-valued on $\DU_n(R)$ if and only if $g(a_0+\sum_{i=1}^{n-1}a_it^i)\in \DU_n(R)^\times$ for all $a_0,\ldots,a_{n-1}\in R$ if and only if $g(a_0)+c _{(a_0,\ldots,a_{n-1})}\in \DU_n(R)^\times$ for all $a_0,\ldots,a_{n-1}\in R$ if and only if (by (1)) $g(a_0) \in R^\times$ for every $a_0\in R$ if and only if $g$ is unit-valued on $R$.   
\end{remark}

\begin{remark}\label{centeralizer}
\begin{enumerate}
\item The image of $\DU_n(R)$ in $\Ut_n(R)$ is called the set of $n$ by $n$ upper triangular Toeplitz matrices (see, for example, ~\cite{Toeplitz}). So, From now on we identify $\DU_n(R)$ with its isomorphic image in $\Ut_n(R)$ via Proposition~\ref{dualistr}. That is, $\DU_n(R)$ is the subring of $\Ut_n(R)$ consisting of all $n$ by $n$ upper triangular Toeplitz matrices.
\item It is not hard to see that for a matrix $A\in M_n(R)$ the equation $AJ_n=J_nA$ holds if and only if $A$ is an upper triangular Toeplitz matrix, that is, $A\in \DU_n(R)$ or equivalently $A=a_0I_n+\sum_{i=1}^{n-1}a_iJ_n^i$ for some $a_0,\ldots, a_{n-1}\in R$ (see, for example~\cite[Lemma~4.3]{centerofJor}). In other words, the centralizer of $J_n$ in $M_n(R)$ is just $\DU_n(R)$. Consequently, $\DU_n(R)$ is a maximal commutative subring (also subalgebra) of $M_n(R)$ since any commutative subring (subalgebra) of $M_n(R)$ containing $\DU_n(R)$ should be contained in the centralizer of $J_n$.  But, therefore, we that $\DU_n(R)$ is a maximal commutative subring (also subalgebra) of $\Ut_n(R)$. 
\item The ring $\DU_n(R)$ can be also viewed as a subring of the ring of lower matrices $\Lt_n(R)$. Indeed, by means of transposition, we have the following embedding
\[a_0+\sum\limits_{i=1}^{n-1}a_it^i\mapsto a_0I_n+\sum\limits_{i=1}^{n-1}a_i(J_n^t)^i,\] where $J_n^t$ is the transpose matrix of $J_n$. We leave the details to the reader.
\item The ring $\DU_n(R)$ is a special case of modular algebras, that is, quotient rings of the form $R[x]/(p(x))$, where $p$ is irreducible over $R$. For permutation polynomials on modular algebras over finite fields, we refer the interested reader to \cite{Modular1}.
\item The polynomial functions on $\DU_2(R)$ 
have been investigated for the case $R$ is a residue class ring of modulo integers in~\cite{Haki}, and then for an arbitrary finite commutative ring in~\cite{polysev}.
\end{enumerate}

\end{remark}

\section{One variable scalar polynomial functions}\label{sec:onevariable}
In this section, we determine the null ideal for one variable scalar
polynomial functions on $\Ut_n(\Fq)$, find their canonical representatives, and obtain the corresponding counting result. 
Throughout, for a matrix $A$ over the finite field $\Fq$, let $m_A$ stand for the minimal polynomial of $A$,
 that  is, $m_A$ is the monic polynomial of minimal degree having the property
$m_A(A)=0$ and $m_A\in \Fq[x]$.
\begin{lemma}\label{minimalnil}
Let  $a\in \Fq $ and   
$A=aI_n+J_n$, where $J_n$ as in Lemma~\ref{nJordan}.
Then $m_A(x)=(x-a)^n$.
\end{lemma}
\begin{proof}
We have $A-aI_n=J_n$. By Lemma~\ref{nJordan}, $J_n^n=0$ with $J_n^{n-1}\neq 0$. So $(x-a)^n$ is null on $A$.

We now show that no monic polynomial of degree less than $n$ is null on $A$. Let $f\in \Fq[x]$ be monic with $\deg f=d<n$. Expanding $f$ in powers of $(x-a)$ gives
$f(x)=\sum_{i=0}^{d} b_i(x-a)^i$ and $b_d=1$. Substituting $x=A$ gives $f(A)=\sum_{i=0}^{d} b_i J_n^i$. For $0\le i\le d<n$, the matrix $J_n^i$ has $1$'s on the $i$-th superdiagonal and zeros elsewhere. In particular, its $(1,1+d)$-entry equals $1$ when $i=d$ and $0$ otherwise. Hence, the only term contributing to the $(1,1+d)$-entry of $f(A)$ is the one with $i=d$, which has the coefficient $b_d=1$. Therefore, $f(A)\ne 0$.
Combining these gives $(x-a)^n$ is the monic polynomial of the least degree satisfying $f(A)=0$. Since $\Fq$ is a field, this polynomial is the minimal polynomial of $A$, and  so $m_A(x)=(x-a)^n$.
\end{proof}

Recall from Definition~\ref{defnullide} that for an $R$-algebra $A$ and a subset $B\subseteq A$, $\Nul{R}{B}$ stands for the null ideal on $B$.
\begin{theorem}\label{monicnull}
Let $\Fq$ be a finite field and let $n\ge 1$. Then
\[
\Nul{\Fq}{\Ut_n(\Fq)}
=((x^q-x)^n).
\]

\end{theorem}

\begin{proof}
Without loss of generality, we may assume that $n\ge 1$.
Since \(\Fq[x]\) is a principal ideal domain, write $\Nul{\Fq}{\Ut_n(\Fq)}=(m(x))$ for some monic polynomial \(m(x)\in\Fq[x]\).
Now, for every $A\in \Ut_n(\Fq)$, the minimal polynomial  $m_A(x)\mid m(x)$ since $m(A)=0$. Setting $L(x)=\operatorname{lcm}\{m_A(x)\colon A\in \Ut_n(\Fq)\}$, we obtain $L(x)\mid m(x)$. On the other hand, by construction, $ L(x)\in \Nul{\Fq}{\Ut_n(\Fq)}$, whence  $m(x)\mid L(x)$. Therefore, $m(x)= L(x)$.

By Lemma~\ref{minimalnil}, $(x-a)^n\mid m(x)$ for every $a \in \Fq$. Since the factors $(x-a)^n$ are pairwise coprime, \[\prod\limits_{a\in \Fq}(x-a)^n=(x^q-x)^n\mid  m(x).\]

Now, to show $m(x)=  (x^q-x)^n$ it remains to show that $m(x)\mid  (x^q-x)^n$. So, consider $A\in \Ut_n(\Fq)$. Then the characteristic polynomial of $A$ is $c_A=\prod_{i=1}^n(x-a_i)$ with $a_i \in \Fq$, so $c_A \mid (x^q-x)^n$. Thus, by the Cayley--Hamilton theorem, $m_A(x) \mid c_A$, hence
$m_A(x)\mid  (x^q-x)^n$. Therefore, $m(x)\mid  (x^q-x)^n$.

\end{proof}

Recall that we treat the ring $\DU_n(\Fq)$ as a subring of $\Ut_n(\Fq)$ by embedding of Proposition~\ref{dualistr}.  

\begin{corollary}\label{duallikeupper}
    Let $\Fq$ be a finite field. Then
    \begin{enumerate}
       \item $\Nul{\Fq}{ \DU_n(\Fq)}=\Nul{\Fq}{ \Ut_n(\Fq)}$;
        \item $(\SF(\Ut_n(\Fq)),+,\cdot)\cong (\SF(\DU_n(\Fq)),+,\cdot)$;
    \item   $(\SF(\Ut_n(\Fq)),\circ)\cong (\SF(\DU_n(\Fq)),\circ)$.
    \end{enumerate}
\end{corollary}
\begin{proof}
By Theorem~\ref{monicnull} and Fact~\ref{constwithNull},  it suffices to show that $\Nul{\Fq}{ \DU_n(\Fq)}=((x^q-x)^n)$. 
But it is not hard to see that the same argument given in the proof of Theorem~\ref{monicnull} is still valid here. We leave the details to the reader.
\end{proof}

\begin{theorem}\label{canonicrep}
Let $\Ut_n(\Fq)$ be the ring of upper triangular $n\times n$ matrices over a finite field $\Fq$. Then every scalar polynomial function on $\Ut_n(\Fq)$ can be represented uniquely by a polynomial \[a_0+a_1x+\cdots+a_{nq-1}x^{nq-1},\;a_i\in \Fq.\]
In particular, the number of scalar polynomial functions on $\Ut_n(\Fq)$ is $q^{nq}$.
\end{theorem}
\begin{proof}
Let $F\colon \Ut_n(\Fq)\longrightarrow  \Ut_n(\Fq) $  be a scalar polynomial function represented by some nonzero polynomial $f\in \Fq[x]$. Since $F$ is not the zero function, $f\notin \Nul{\Fq}{\Ut_n(\Fq)}$. By Euclidean division, there exist $g,r\in \Fq[x]$ such that
$f(x)=g(x)(x^q-x)^n+r(x)$  with $\deg r\le nq-1$ and $r\ne 0$. But then $f(A)=r(A)$ for every $A\in \Ut_n(\Fq)$ since, by Theorem~\ref{monicnull}, $(x^q-x)^n$ is null on $\Ut_n(\Fq)$. Hence, $r$ represents $F$.

For uniqueness, suppose that there exist $h, h_1\in  \Fq[x]$ of degree at most $nq-1$ that induce the same scalar function, i.e.,  $h (A)=h_1(A)$ for every $A\in \Ut_n(\Fq)$.
Then the polynomial $h_2(x)=h(x)-h_1(x)\in \Nul{\Fq}{\Ut_n(\Fq)}$ and $\deg h_2 \leq nq-1$. Therefore, $h_2=0$ since, by Theorem~\ref{monicnull}, $\Nul{\Fq}{\Ut_n(\Fq)}=((x^q-x)^n)$. Thus, $h=h_1$. This shows the uniqueness from which the last statement follows. 
\end{proof}

Let $\SF(M_n(\Fq))$ and $\SF(\Ut_n(\Fq))$ denote the rings of
scalar polynomial functions on $M_n(\Fq)$ and $\Ut_n(\Fq)$, respectively,
each with pointwise operations.

\begin{corollary}\label{cor:restriction}
Let $\psi\colon\SF(M_n(\Fq))\longrightarrow\SF(\Ut_n(\Fq))$
be the restriction map $F\mapsto F\restriction_{\Ut_n(\Fq)}$.
Then\textup{:}
\begin{enumerate}
    \item $\psi$ is a ring epimorphism\textup{;}
    \item $\SF(\Ut_n(\Fq))\cong\SF(M_n(\Fq))/\ker\psi$\textup{;}
    \item $|\ker\psi|=q^{\delta-nq}$, where $\delta=q+q^2+\cdots+q^n$.
\end{enumerate}
\end{corollary}

\begin{proof}
(1) and (2) are routine verifications.

For (3), \cite[Theorem~1]{Brawscal} gives $|\SF(M_n(\Fq))|=q^\delta$.
Combined with Theorem~\ref{canonicrep},  this gives
$|\SF(\Ut_n(\Fq))|=q^{nq}$. Then 
part (2) yields $|\ker\psi|=q^\delta/q^{nq}=q^{\delta-nq}$.
\end{proof}
\begin{remark}\label{uperisolower}
  All the previous results involving $\Ut_n(\Fq)$  remain valid when $\Ut_n(\Fq)$ is replaced by the ring of lower triangular matrices $\Lt_n(\Fq)$. More generally, over any commutative ring $R$ we have
\[(\SF(\Ut_n(R)),\circ)\cong (\SF(\Lt_n(R)),\circ),\;\text{and}\;(\SF(\Ut_n(R)),+,\cdot)\cong (\SF(\Lt_n(R)),+,\cdot).\] This is because $\NulR{\Ut_n(R)}=\NulR{\Lt_n(R)}$. Indeed, for  a polynomial $f\in R[x]$  and a matrix $A\in \Ut_n(R)$, we always have the equality 
\begin{equation}\label{trancomev}
  (f(A))^t= f(A^t), \text{ where } A^t \text{ is the transpose of }A.  
\end{equation}
  Also, every element of $\Lt_n(R)$ is a transpose of an element of $\Ut_n(R)$ and vice versa.
But then $f\in \NulR{\Ut_n(R)}$ if and only if $f\in \NulR{\Lt_n(R)}$.
   We shall see that these isomorphisms extend to the set of all triangularisable matrices, which properly contains both $\Ut_n(R)$ and $\Lt_n(R)$.
\end{remark}

Recall that  a matrix $A\in M_n(R)$ is \emph{triangularisable} if it is similar  to a matrix $B\in \Ut_n(R)\cup\Lt_n(R)$, i.e., $A=C^{-1}BC$ for some invertible matrix $C\in  M_n(R)$. Let $\TR_n(R)$ denote the set of triangularisable $n\times n$ matrices over $R$. We emphasize that $\TR_n(R)$ is in general only a set, not a subring of $M_n(R)$, as it need not be closed under addition; nevertheless, it is closed under polynomial evaluations, which is all that is required for the scalar polynomial function theory below.

\begin{theorem}\label{trisotr}
Let $R$ be a commutative ring, $\TR_n(R)$ the set of triangularisable matrices and $\Ut_n(R)$ the upper triangular matrices over $R$. Then 
\begin{enumerate}
\item $\TR_n(R) $ is closed with respect to polynomial evaluations;
      \item $(\SF(\Ut_n(R)),+,\cdot)\cong (\SF(\TR_n(R)),+,\cdot)$;
    \item   $(\SF(\Ut_n(R)),\circ)\cong (\SF(\TR_n(R)),\circ)$.
 \end{enumerate} 
  \end{theorem}
  \begin{proof}
  (1) If $f\in R[x]$ and $A=C^{-1}BC$ for some invertible matrix $C\in  M_n(R)$, then $f(A)=C^{-1}f(B)C$. In particular, if $A\in \TR_n(R)$, i.e.\ $B\in \Ut_n(R)$ (or $B\in \Lt_n(R)$), then $f(A)\in \TR_n(R)$ since $f(B)\in \Ut_n(R) $ (or $f(B)\in \Lt_n(R)$). Therefore, for every $f\in R[x]$, $f(\TR_n(R))\subseteq \TR_n(R) $.
  
To prove (2) and (3), by Fact~\ref{constwithNull} it is enough to show that $\NulR{\Ut_n(R)}=\NulR{\TR_n(R)}$.
Evidently, the inclusion $\NulR{\TR_n(R)}\subseteq  \NulR{\Ut_n(R)}$ follows from $\Ut_n(R) \subseteq \TR_n(R)$. For the reverse, let $f\in \NulR{\Ut_n(R)}$ and $A\in \TR_n(R)$, say $A=C^{-1}BC$ for some invertible matrix $C$ and $B\in \Ut_n(R) \cup \Lt_n(R)$. Then $f(B)=0$ since, by Remark~\ref{uperisolower}, $\NulR{\Ut_n(R)}=\NulR{\Lt_n(R)}$.  Therefore, \[f(A)=C^{-1}f(B)C=0,\]   from which $f\in \NulR{\TR_n(R)}$.
\end{proof}

\begin{corollary}\label{unionisotr}
    Let $R$ be a commutative ring. Then the following statements hold:
    \begin{enumerate}
\item $\Ut_n(R)\cup \Lt_n(R)$ is closed with respect to polynomial evaluations;
      \item $(\SF(\Ut_n(R)\cup \Lt_n(R)),+,\cdot)\cong (\SF(\Ut_n(R)),+,\cdot)\cong (\SF(\TR_n(R)),+,\cdot)$;
    \item   $(\SF(\Ut_n(R)\cup \Lt_n(R)),\circ)\cong (\SF(\Ut_n(R)   ),\circ)\cong (\SF(\TR_n(R)),\circ)$.
 \end{enumerate} 
\end{corollary}
\begin{proof}
    For (1), if $A\in\Ut_n(R)\cup\Lt_n(R)$ and $f\in R[x]$, then $f(A)\in\Ut_n(R)$ when $A\in\Ut_n(R)$ and $f(A)\in\Lt_n(R)$ when $A\in\Lt_n(R)$; in either case $f(A)\in\Ut_n(R)\cup\Lt_n(R)$, so the set is closed under polynomial evaluations.
     Now, by Fact~\ref{constwithNull} and Theorem~\ref{trisotr}, to complete the proof we need only show that $\NulR{\Ut_n(R)\cup \Lt_n(R)}=\NulR{\TR_n(R)}$.
     Since $\Ut_n(R)\subseteq  \Ut_n(R)\cup \Lt_n(R)\subseteq \TR_n(R)$, we see that 
     \[\NulR{\TR_n(R)}\subseteq \NulR{\Ut_n(R)\cup \Lt_n(R)}  \subseteq \NulR{\Ut_n(R)}.\] But, by the proof of Theorem~\ref{trisotr},
     $\NulR{\TR_n(R)}=\NulR{\Ut_n(R)}$. Therefore, $\NulR{\TR_n(R)}=\NulR{\Ut_n(R)\cup \Lt_n(R)} =\NulR{\Ut_n(R)}$.
\end{proof}
\section{Scalar polynomial permutations on upper triangular matrices}\label{sec:perm}

In this section, we characterize the scalar permutation polynomials on $\Ut_n(\Fq)$, count them, and show that the same characterization holds on $\TR_n(\Fq)$, and on the generalized dual numbers rings $\DU_n(\Fq)$. 
 
 For a matrix $A=(a_{ij})$,  let $\Di(A)= (a_{11},\ldots, a_{nn})$, that is, $\Di(A)$ denote the tuple of diagonal entries of $A$. Then, one sees easily that if $A $ is an upper (lower) triangular matrix a $ r\Fq$, 
 $$\Di(rA^m)= (ra_{11}^{m},\ldots, ra_{nn}^{m}) \text{ for every }m\ge1.$$
In general, we have the following lemma which is true when we replace the upper triangular matrices by lower triangular matrices.
\begin{lemma}\label{diagonal-reduction}
Let $A\in \Ut_n(\Fq)$ and assume that $\Di(A)= (a_{1},\ldots, a_{n})$. Then  $\Di (f(A))
=(f(a_1),\dots,f(a_n))$ for any polynomial $f \in \Fq[x]$.
\end{lemma}

\begin{lemma}\label{inducbase}
Let $R$ be a commutative ring and $f\in R[x]$. Then $f$ represents a permutation on $\DU_2(R)$ if and only if the following two conditions hold:
\begin{enumerate}
       \item $f$ is a permutation polynomial on  $R$;
       \item $f'(r)\in R^\times$ for each $r\in R$.
   \end{enumerate}
\end{lemma}
\begin{proof}
($\Rightarrow$) Assume that $f$ is a permutation polynomial on $\DU_2(R)$. We prove (1). Clearly, the restriction of $f$ to $R$ defines a one-to-one map on $R$. To show this map is surjective, let $b\in R $. Then $b+t\in \DU_2(R)$, where $t=x+(x^2)$. Since $f$ is a permutation polynomial on $\DU_2(R)$, there exist $a,c\in R$ such that $f(a+ct)=b+t$. By Taylor expansion (using $t^2=0$), \[f(a+ct)=f(a)+cf'(a)t=b+t.\] Hence $f(a)=b$, whence $f$ permutes $R$. To show (2), let $r\in R$. Then $f(r)+t\in \DU_2(R)$. Since $f$ is a permutation polynomial on $\DU_2(R)$, there exist $a,b\in R$ with $f(a+bt)=f(r)+t$. Thus, by Taylor expansion, \[f(a+bt)=f(a)+bf'(a)t=f(r)+t.\]
Hence $f(a)=f(r)$ and $bf'(a)=1$. But injectivity of $f$ on $R$ gives $a=r$ and $bf'(r)=1$, so $ f'(r)\in R^\times$.

($\Leftarrow$) Now, assume that (1) and (2) hold. We show that $f$ is a permutation polynomial on $\DU_2(R)$. For injectivity, assume $f(a+bt)=f(c+dt)$ for $a,b,c,d\in R$. Then, by Taylor expansion, $f(a)+bf'(a)t=f(c)+df'(c)t$. Thus $f(a) =f(c) $ and $ bf'(a)= df'(c)$. Hence, since $f$ is a permutation polynomial on $R$, $a=c$, and since $f'(a)$ is a unit, $b=d$. For surjectivity, consider $a+bt\in \DU_2(R)$, where $a,b\in R$. Since $f$ is a permutation on $R$, there exists $c\in R$ such that $f(c)=a$. Also, by assumption, $f'(c)\in R^\times$. Then $c+(f'(c))^{-1}bt\in \DU_2(R)$, and we have \[f(c+(f'(c))^{-1}bt)=f(c)+f'(c)(f'(c))^{-1}bt=a+bt.\]
\end{proof}
\begin{proposition}\label{dualper}
   Let $n\ge 2$, $R$ a commutative ring, and $f\in R[x]$. Then $f$ represents a permutation on $\DU_n(R)$ if and only if the following two conditions hold:
   \begin{enumerate}
       \item $f$ is a permutation polynomial on  $R$;
       \item $f'(r)\in R^\times$ for each $r\in R$.
   \end{enumerate}
\end{proposition}

\begin{proof}

$(\Rightarrow)$ Assume that $f$ is a permutation on $\DU_{n}(R)$. For (1), the restriction of $f$ to $R\subseteq\DU_{n}(R)$ is injective. To prove surjectivity of $f$ on $R$, given $b\in R$, choose $s\in\DU_{n}(R)$ with $f(s)=b$. Write $s=a_0+\sum_{i=1}^{n-1}a_it^i=a_0+s'$ with $a_0\in R$ and
$s'=\sum_{i=1}^{n-1}a_it^i\in(t)$. Taylor expansion gives $f(s)=f(a_0)+ c=b$ with $c\in(t)$. Comparing the constant components in $R$ of $f(s)=b$ gives $f(a_0)=b$, so $f$ is surjective on $R$. For (2), fix $r\in R$. Since $f(r)+t\in\DU_{n}(R)$, surjectivity yields $a_0,\dots,a_{n-1}\in R$ with $f\bigl(a_0+\sum_{i=1}^{n-1}a_it^i\bigr)=f(r)+t$. Taylor expansion gives $f(a_0)+f'(a_0)a_1t+c\,t^2=f(r)+t$
for some $c\in\DU_{n}(R)$. Comparing constant terms and coefficients, $f(a_0)=f(r)$ and $f'(a_0)a_1=1$. By~(1), $a_0=r$; hence $f'(r)a_1=1$ and $f'(r)\in R^\times$.
    
($\Leftarrow$) Assume  that (1) and (2) hold. We use induction on $n\ge 2$. The case $n=2$ holds by Lemma~\ref{inducbase}. Now, assume that the statement is true for $\DU_n(R)$ with $n\ge 2$ and we prove the statement for $\DU_{n+1}(R)$.

First we show $f$ is surjective on $\DU_{n+1}(R)$.   Let $b_0 +\sum\limits_{i=1}^{n}b_it^i\in \DU_{n+1}(R)$, where $b_0,\ldots,b_n\in R$. Then, by the induction hypothesis (since $\DU_n(R)\cong\DU_{n+1}(R)/(t^n)$), there exist  $a_0,\ldots,a_{n-1}\in R $ such that 
  \begin{equation}\label{inducstep}
      f\Bigl(a_0 +\sum\limits_{i=1}^{n-1}a_it^i\Bigr)=b_0 +\sum\limits_{i=1}^{n-1}b_it^i +mt^n \text{ for some } m\in R.
  \end{equation}
Since $f'$ is unit-valued on $R$, it is unit-valued on $\DU_{n+1}(R)$ by Remark~\ref{unitsindual}. So, $f'(a_0 +\sum_{i=1}^{n-1}a_it^i)\in DU_{n+1}(R)^\times$. Then, writing $c=f'(a_0 +\sum_{i=1}^{n-1}a_it^i)^{-1}$, consider  the element 
$a_0 +\sum_{i=1}^{n-1}a_it^i+c(b_n-m)t^n\in \DU_{n+1}(R)$. By Taylor expansion,
   \begin{align*}    
   f\Bigl(a_0 +\sum\limits_{i=1}^{n-1}a_it^i+c(b_n-m)t^n\Bigr) &=f\Bigl(a_0 +\sum\limits_{i=1}^{n-1}a_it^i\Bigr)+f'\Bigl(a_0 +\sum\limits_{i=1}^{n-1}a_it^i\Bigr)c(b_n-m)t^n\\
   & \overset{\eqref{inducstep}}{=}b_0 +\sum\limits_{i=1}^{n-1}b_it^i +mt^n+ (b_n-m)t^n=b_0 +\sum\limits_{i=1}^{n}b_it^i.\end{align*} 
   This shows surjectivity. Now, consider $a_i, b_i\in R $ for $i=0,\ldots,n$ such that $f(a_0 +\sum_{i=1}^{n}a_it^i)=f(b_0 +\sum_{i=1}^{n}b_it^i)$. Then, on $\DU_{n+1}(R)/(t^n)$,
   \[f\Bigl(a_0 +\sum\limits_{i=1}^{n}a_it^i\Bigr)=f\Bigl(b_0 +\sum\limits_{i=1}^{n}b_it^i\Bigr) \pmod{t^n}.\]
   Hence, by the induction  hypothesis, $a_i=b_i$ for $i=0,\ldots, n-1$. Thus, by Taylor expansion,
   \begin{align*}
   f\Bigl(a_0 +\sum\limits_{i=1}^{n-1}a_it^i\Bigr)&+f'\Bigl(a_0 +\sum\limits_{i=1}^{n-1}a_it^i\Bigr)a_nt^n  = f\Bigl(a_0 +\sum\limits_{i=1}^{n}a_it^i\Bigr)
    =f\Bigl(a_0 +\sum\limits_{i=1}^{n-1}a_it^i+b_nt^n\Bigr)\\
  & =f\Bigl(a_0 +\sum\limits_{i=1}^{n-1}a_it^i\Bigr)+f'\Bigl(a_0 +\sum\limits_{i=1}^{n-1}a_it^i\Bigr)b_nt^n.
   \end{align*}
   Thus $f'(a_0 +\sum_{i=1}^{n-1}a_it^i)a_nt^n=f'(a_0 +\sum_{i=1}^{n-1}a_it^i)b_nt^n$, whence $a_n=b_n$ since $f'(a_0 +\sum_{i=1}^{n-1}a_it^i)\in  \DU_{n+1}(R)^\times$. 
\end{proof}

The following classical proposition, due to N\"{o}bauer~\cite[Theorem~2.3]{Nopercon} (see also Nechaev~\cite[Theorem~3]{Necha}), characterizes permutation polynomials over finite local rings.

\begin{proposition}[N\"{o}bauer]\label{Nechaprop}
Let $R$ be a finite local ring with residue field $\Fq$, $R \neq \Fq$, and $f \in R[x]$. Then $f$ is a permutation polynomial on $R$ if and only if:
\begin{enumerate}
\item $\bar{f}$ is a permutation polynomial on $\Fq$;
\item $\bar{f}'(a)\neq 0$ for every $a \in \Fq$.
\end{enumerate}
\end{proposition}
In the next Theorem, we  show that  the property to be a permutation polynomial on $\Ut_n(\Fq)$ is equivalent  each of the following: $f$ is a permutation polynomial on $\TR_n(\Fq)$; on $\Lt_n(\Fq)$; on $\Lt_n(\Fq)\cup \Ut_n(\Fq)$; or on $\Fq[x]/(x^n)$ (compare this with Proposition~\ref{Nechaprop}). 
\begin{theorem}\label{th:PermEquiv}
Let $\Fq$  be a finite field and $f\in \Fq[x]$. 
Then the following  statements are equivalent:
\begin{enumerate}
\item $f$ is a   permutation polynomial on $\TR_n(\Fq)$ for all $n\ge 1$;
\item$f$ is a   permutation polynomial on $\Ut_n(\Fq)$ for all $n\ge 1$;
\item$f$ is a   permutation polynomial on $\Lt_n(\Fq)$ for all $n\ge 1$;
\item$f$ is a   permutation polynomial on $\Lt_n(\Fq)\cup \Ut_n(\Fq)$ for all $n\ge 1$;
\item $f$ is a permutation polynomial on $\DU_n(\Fq)$ for  all $n\ge 1$;
\item $f$ is a   permutation polynomial on $\TR_n(\Fq)$ for some $n\ge 2$;
\item$f$ is a   permutation polynomial on $\Ut_n(\Fq)$ for some $n\ge 2$;
\item $f$ is a permutation polynomial on $ \Lt_n(\Fq)$ for some $n\ge 2$;
\item$f$ is a   permutation polynomial on $\Lt_n(\Fq)\cup \Ut_n(\Fq)$ for some $n\ge 2$;
\item $f$ is a permutation polynomial on $ \DU_n(\Fq)$ for  some $n\ge 2$;
\item $f$ is a permutation polynomial on $\Fq$ and $f'(a)\ne 0$  for every $a\in \Fq$.
\end{enumerate}
\end{theorem}
\begin{proof} 
Fix $n\ge 1$. Then  by Remark~\ref{uperisolower}, Corollary~\ref{unionisotr}, and Corollary~\ref{duallikeupper},
we have the following isomorphisms of monoids
\[\SF(\TR_n(\Fq) )\cong \SF(\Ut_n(\Fq) )\cong \SF(\Lt_n(\Fq) )\cong \SF( \Lt_n(\Fq)\cup \Ut_n(\Fq))\cong \SF(\DU_n(\Fq) ). \]
Hence, by Corollary~\ref{equivperpol}, the following equivalences hold:
$  (1)\equiv(2)\equiv (3)\equiv(4)\equiv (5)$, and $(6)\equiv (7)\equiv(8)\equiv (9)\equiv(10)$. 

To complete the proof, it suffices to see that  by Proposition~\ref{dualper}, $ (5)\equiv(10)\equiv (11)$. 
\end{proof}

\begin{remark}\label{infperm}

     Theorem~\ref{th:PermEquiv} is still valid in the infinite case. Indeed, if we replace the finite field $\Fq$ with an infinite field $\mathbb{F}$, then by \cite[Theorem~5]{Brawscal}, we have that $ (1)\equiv(6)\equiv (11)$. Also, by Proposition~\ref{dualper}, follows that $(5)\equiv (10)\equiv (11)$. 
     
     In addition, using transposition of matrices yields $ (2)\equiv(3)$ and $ (7)\equiv(8)$. This follows by Equation~\ref{trancomev} and the fact that the transposition is a bijection between $\Ut_n(\mathbb{F})$ and $\Lt_n(\mathbb{F})$. 
     
     Now, we consider the equivalences $ (2)\equiv(4)$ and $ (7)\equiv(9)$. We show only the first one, and the second is similar. $ (2)\Rightarrow(4)$  If $n=1$, then $\Ut_n(\mathbb{F})=\Ut_n(\mathbb{F})\cup \Lt_n(\mathbb{F})$ and there is nothing to prove. So, assume that $n>1$ and let    $B\in \Ut_n(\mathbb{F})\cup \Lt_n(\mathbb{F})$. Then $B\in \Ut_n(\mathbb{F})$ or $B^t\in \Ut_n(\mathbb{F})$. Say   $B^t\in \Ut_n(\mathbb{F})$. Since $f$ is a permutation polynomial on $\Ut_n(\mathbb{F})$ there exists $A\in \Ut_n(\mathbb{F})$ such that $f(A)=B^t$, whence  $f(A^t)=B$. This shows the surjectivity.  Now, let $A_1,A_2\in  \Ut_n(\mathbb{F})\cup \Lt_n(\mathbb{F})$ such that \[f(A_1)=f(A_2)=C\in \Ut_n(\mathbb{F})\cup \Lt_n(\mathbb{F}).\] Then, $C\in \Ut_n(\mathbb{F})$ or $C^t\in   \Ut_n(\mathbb{F})$. Say $C^t\in   \Ut_n(\mathbb{F})$. Hence, if  $C^t$ is diagonal, we claim that $A_1$ and $A_2$ are diagonal. But then $A_1=A_2$ by the assumption on $f$. To see this, assume to  the contrary for instance $A_1^t$ is not diagonal. Then we may assume that $A_1^t\in \Ut_n(\mathbb{F})\setminus \Lt_n(\mathbb{F})$  (the case $A_1^t\in \Lt_n(\mathbb{F})\setminus \Ut_n(\mathbb{F}) $ is similar since $f$ is a permutation on $\Lt_n(\mathbb{F})$. Thus, for the diagonal matrix $D$ where $\Di(D)=\Di(A_1^t)$ we have that $f(D)=f(A_1^t)=C^t$ which contradicts the fact that  $f$ is injective on $\Ut_n(\mathbb{F})$. So, we may assume  $C^t$ is not diagonal, i.e., $C^t\in \Ut_n(\mathbb{F})\setminus \Lt_n(\mathbb{F})$.    Hence, by the property  being a closed set, $\Lt_n(\mathbb{F})$ contains neither $A_1^t$ nor $A_2^t$. Thus $A_1^t, A_2^t\in \Ut_n(\mathbb{F})$, and therefore, $A_1^t= A_2^t$ since $f$ is injective on $\Ut_n(\mathbb{F})$.
      The other direction is similar and is left to the reader. 
      
      To end the proof, it suffices to show that $(1)\Rightarrow(2)\Rightarrow(7)\Rightarrow(11)$. $(1)\Rightarrow(2)$  Since $f$  is injective on $\Ut_n(\mathbb{F})\cup \Lt_n(\mathbb{F})$ for every $n\ge 1$, we have that $f$ is injective on $\Ut_n(\mathbb{F})$ for every $n\ge 1$. To show surjectivity, we proceed by induction. The case $n=1$ is trivial. So, assume that $f$ is surjective on $\Ut_l(\mathbb{F})$ for every $n>l\ge 1$. Now, let $B\in \Ut_n(\mathbb{F})$. Then we show that there exists $A\in \Ut_n(\mathbb{F})$ such that \begin{equation}\label{surjeq}
    f(A)=B.
        \end{equation} If $\bar{B}$ the submatrix of $B$ obtained by deleting the last row and the last column, then by induction there exists $\bar{A}\in \Ut_{n-1}(\mathbb{F})$ such that $f(\bar{A})=\bar{B}$.  Write $B=(b_{ij})_{1\le i,j\le n}$ with ($b_{ij}=0$ for $i>j$) and $\bar{A}=(a_{ij})_{1\le i,j\le n-1}$ with ($a_{ij}=0$ for $i>j$). So, we can write $A = \begin{pmatrix}
\bar{A} & \bar{a} \\
\mathbf{0} & a_{nn}
\end{pmatrix}$, where $\bar{a}=(a_{1\,n-1},
\ldots,a_{n-1\,n-1})^t$. 
Since $f$ is a permutation on $\mathbb{F}$, $a_{nn}$ is not only determined but also satisfies $f(a_{nn})=b_{nn}$. So, to determine $A$ completely we need only to determine $\bar{a}$.  Also, 
\[f(A) = \begin{pmatrix}
f(\bar{A}) & \bar{c} \\
\mathbf{0} & f(a_{nn})
\end{pmatrix}=\begin{pmatrix}
\bar{B} & \bar{c} \\
\mathbf{0} & b_{nn}
\end{pmatrix}, \text{ where } \bar{c}=(c_{1\,n},
\ldots,c_{n-1\,n})^t \text{ depends on }   A.\]   Then by \cite[Lemma~5]{Recformula},
\begin{equation}\label{entrieseq}
 c_ {in}=
a_{in}\,f[a_{ii},a_{nn}]
+
\sum_{k=2}^{n-i}
\;\;
\sum_{i=i_0<i_1<\cdots<i_k=n}
a_{i_0i_1}\cdots a_{i_{k-1}i_k}\,
f[a_{i_0i_0},\ldots,a_{i_ki_k}], i=1,\ldots,n-1,  
\end{equation}
where $f[e_0,\ldots,e_k]$ is the $k$-th divided differences of $f$. We note here that \[
f[a_{ii},a_{nn}] =
\begin{cases}
\dfrac{f(a_{ii}) - f(a_{nn})}{a_{ii} - a_{nn}}, & a_{ii} \ne a_{nn}, \\[2mm]
f'(a_{ii}), & a_{ii} = a_{nn}.
\end{cases}
\] Hence, $f[a_{ii},a_{nn}]\ne 0$  since $f$ is injective $f'(a)\ne 0$ for every $a\in \mathbb{F}$. Thus, by means of Equation~\ref{surjeq}, we have that
\begin{equation}\label{entrieseq1}
 b_ {in}=
a_{in}\,f[a_{ii},a_{nn}]
+
\sum_{k=2}^{n-i}
\;\;
\sum_{i=i_0<i_1<\cdots<i_k=n}
a_{i_0i_1}\cdots a_{i_{k-1}i_k}\,
f[a_{i_0i_0},\ldots,a_{i_ki_k}], i=1,\ldots,n-1.  
\end{equation}
Thus, \begin{equation}\label{solverec}
 a_ {in}=\frac{b_{in}-\sum_{k=2}^{n-i}
\;\;
\sum_{i=i_0<i_1<\cdots<i_k=n}
a_{i_0i_1}\cdots a_{i_{k-1}i_k}\,
f[a_{i_0i_0},\ldots,a_{i_ki_k}]}{f[a_{ii},a_{nn}]},
  i=1,\ldots,n-1.  
\end{equation}
The entries on the right hand side of (\ref{solverec}) lie in $\bar{A}$ or below $a_{in}$. Therefore, we can find $a_{in}$ for $i=1,\ldots, n-1$, but starting from below upward. First, finding $a_{n-1 n}$, we have that $a_{n-1  n}=\frac{b_{n-1  n}}{f[a_{n-1 n-1},a_{nn}]}$. Keeping on this procedure, we find the other entries, and therefore $f$ is surjective on $\Ut_n(\mathbb{F})$. The implication $(2)\Rightarrow (7)$ is trivial. $(7)\Rightarrow (11)$ Assume that $f$ is a permutation polynomial on $\Ut_n(\mathbb{F})$ for some $n\ge 2$. If $f'(a)=0$ for some $a\in \mathbb{F}$, then \[f(aI_n)=f(aI_n)+f'(a)J_n^{n-1}=f(aI_n+J_n^{n-1})\] which contradicts the fact that $f$ is permutation polynomial on $\Ut_n(\mathbb{F})$. To finish the argument, it is sufficient to show that $f$  permutes the set of scalar matrices over $\mathbb{F}$. Then, we need only show the surjectivity since the set of scalar matrices is   closed   and  the restriction of $f$ on it is injective. Now, let $b\in\mathbb{F}$. Since $f$ permutes $\Ut_n(\mathbb{F})$, there exists $A\in \Ut_n(\mathbb{F}) $ such that $f(A)=bI_n$. So, if $\Di(A)=(a_1,\ldots,a_n)$, then $\Di(f(A))=(f(a_1),\ldots,f(a_n))=(b,\ldots,b)$. Thus, for $i=1,\ldots,n$, we have
\[f(A)=f(a_iI_n)=bI_n.\] But the fact that  $f$ is injective on $\Ut_n(\mathbb{F})$ implies that $a_1=\cdots=a_n$ and $A=a_1I_n$. This ends the proof.

\end{remark}
\begin{example}\label{perexamp}
    \leavevmode
    \begin{enumerate}
        \item Consider the polynomial $f(x)=x^3+x\in \mathbb{F}_3[x]$. Then,for every $n\ge 1$ by Theorem~\ref{th:PermEquiv}, $f$ is a permutation polynomial on $\Ut_n(\mathbb{F}_3),\Lt_n(\mathbb{F}_3), \Ut_n(\mathbb{F}_3)\cup\Lt_n(\mathbb{F}_3),\TR_n(\mathbb{F}_3)$, and $\DU_n(\mathbb{F}_3)$.
        \item Consider the polynomial $g(x)=x^3+x\in \mathbb{R}[x]$. Then,for every $n\ge 1$ by Remark~\ref{infperm}, $g$ is a permutation polynomial on $\Ut_n(\mathbb{R})$, $\Lt_n(\mathbb{R})$, ...etc. However, since $g$ is not a permutation polynomial on $\mathbb{C}$, for every $n\ge 1$ $g$ is not a permutation polynomial on $\Ut_n(\mathbb{C})$, $\Lt_n(\mathbb{C})$, ...etc. Even though, we have that $\mathcal{SF}_{\mathbb{R}}(\Ut_n(\mathbb{C}))\cong \mathcal{SF}_{\mathbb{R}}(\Ut_n(\mathbb{R}))$ for every $n\ge 1$.
        
    \end{enumerate}
\end{example}
\begin{remark}\label{exforcor}
  Let $\mathbb{F}$ be an algebraically closed field of characteristic zero. Then, by \cite[Theorem 6]{Peralgebraic}, a   polynomial $f\in \mathbb{F}[x]$ is a permutation polynomial on $\mathbb{F}$ if and only if $f=ax+b$ for some $a,b\in \mathbb{F}$ with $a\ne 0$. Clearly, such a polynomial satisfies the conditions of Remark~\ref{infperm}. On the other hand, if  a polynomial $f\in \mathbb{F}[x]$ satisfies the conditions of Remark~\ref{infperm}, then $f $  permutes  $ \mathbb{F}$. But this  implies that $f$ is linear by \cite[Theorem 6]{Peralgebraic}.   Therefore, we have that for every $n\ge 1$ $$\SP(\Ut_n(\mathbb{F}))=(\SF(\Ut_n(\mathbb{F})),\circ)^\times \cong \{ax+b\colon a,b\in \mathbb{F}\text{ with }a\ne 0\}.$$ Furthermore, for every $j\ne l$, we have that assertion (7) of Corollary~\ref{equivperpol} is still true on $ \Ut_j(\mathbb{F})$ and $ \Ut_l(\mathbb{F})$, although $\Ut_j(\mathbb{F})$ and $ \Ut_l(\mathbb{F})$ are infinite.  We leave the details to the reader.  
\end{remark}
\begin{lemma}\label{pairs}
For every pair of functions $F_1,F_2\colon \Fq\longrightarrow  \Fq$ there exists a unique polynomial $f\in\Fq[x] $ with $\deg f\le 2q-1$ such that $f(r)=F_1(r)$ and $f'(r)=F_2(r)$ for all $r\in \Fq$. In particular,  the number of polynomials  $f\in\mathbb{F}_q[x] $ with $\deg f\le 2q-1$
    such that $f$ is a permutation on $\mathbb{F}_q$ and $f'(r)\ne 0$ for each $r\in \mathbb{F}_q$ is $q!(q-1)^q$.
\end{lemma}
\begin{proof}
Let  $F_1,F_2\colon \Fq\longrightarrow  \Fq$. The number of pairs of functions $(F_1,F_2)$ is $q^{2q}$, equal to the number of polynomials over $\Fq$ of degree at most $2q-1$. By the pigeonhole principle, it suffices to construct, for each pair $(F_1,F_2)$, a polynomial $f$ of degree at most $2q-1$ such that $f$ and $f'$ induce $F_1$ and $F_2$, respectively. By Lagrange interpolation, there exist $f_1,f_2\in \Fq[x]$ of degree at most $q-1$ with $f_1(r)=F_1(r)$ and $f_2(r)=F_2(r)$ for each $r$. Then  $f$ a polynomial of degree at most   $2q-1$ such that $f(r)=F_1(r)$ and $f'(r)=F_2(r)$   for each  $r$. The last assertion follows from the first and the fact that the number of pairs $(F_1,F_2)$, where $F_1$ is bijective and $F_2$ maps $\Fq$ into $\Fq^\times$, is $q!(q-1)^q$.
\end{proof}

\begin{theorem}\label{ratioper}
For $n\ge 2$,
\begin{enumerate}
    \item $|\SP(\Ut_n(\Fq))|=|\SP(\TR_n(\Fq))|=q!(q-1)^qq^{(n-2)q}$;
    \item  $\dfrac{|\SP(\Ut_n(\Fq))|}{|\SF(\Ut_n(\Fq))|}=\dfrac{|\SP(\TR_n(\Fq))|}{|\SF(\TR_n(\Fq))|}=\dfrac{q!(q-1)^{q}}{q^{2q}}$.
\end{enumerate}
\end{theorem}

\begin{proof}
By Theorem~\ref{trisotr}, it is enough to prove the statements on $\Ut_n(\Fq)$. Part (2) follows from (1) and Theorem~\ref{canonicrep}.

For (1), by Theorem~\ref{canonicrep} every scalar polynomial function is represented uniquely by a polynomial of degree at most $nq-1$. Let $f\in\Fq[x] $ be a permutation polynomial on $\Ut_n(\Fq)$ with $\deg f\le nq-1$. By Theorem~\ref{th:PermEquiv}, $f$ is a permutation polynomial on $\Fq$  and $f'(r)\ne 0$ for all $r\in \Fq $. If $n=2$, then by Lemma~\ref{pairs}, $f$ can be chosen in $q!(q-1)^q$ ways. Now, assume $n\ge 3$. Then,   by the division algorithm, $f(x)=f_1(x)(x^q-x)^{2}+f_2(x)$,
with $\deg f_1\le (n-2)q-1$ and $ \deg f_2\le 2q-1$. The derivative is $f'(x)=f_1'(x)(x^q-x)^{2}+2f_1(x)(x^q-x)(qx^{q-1}-1)+f_2'(x)$. Since for every $r\in\Fq$, $r^q-r=0$, the first two terms of $f'(x)$ vanish at $r$, giving $f'(r)=f_2'(r)$. Similarly, $f(r)=f_2(r)$. Thus, $f$ represents 
a scalar permutation on $\Ut_n(\Fq)$ if and only if $f_2$ permutes $\Fq$ and $f_2'(r)\ne 0$ for every $r\in\Fq$. Therefore, the number of permutation polynomials $f$ on $\Ut_n(\Fq)$ equals the number of choices of $f_1$ multiplied by the number of choices of $f_2$ for which $f_2$ permutes $\Fq$ and $f_2'(r)\ne 0$ for every $r\in \Fq $. The polynomial $f_1$ is an arbitrary polynomial of degree at most $(n-2)q-1$, which can be chosen in $q^{(n-2)q}$ ways. Also, by Lemma~\ref{pairs}, $f_2$ can be chosen in $q!(q-1)^q$ ways.  Hence \[  |\SP(\Ut_n(\Fq))|=q!(q-1)^qq^{(n-2)q}.\]
\end{proof} 

\begin{remark}
The set $\Ut_n(\Fq)$ has cardinality $q^{n(n+1)/2}$, while $\TR_n(\Fq)$ contains all conjugates of upper triangular matrices and is much larger.
Nevertheless, the  two sets $\Ut_n(\Fq)$ and $\TR_n(\Fq)$ have isomorphic scalar polynomial function algebras by Theorem~\ref{trisotr}. In particular, the count $|\SP(\TR_n(\Fq))|=q!(q-1)^qq^{(n-2)q}$ in Theorem~\ref{ratioper} is the same as for $\Ut_n(\Fq)$, even though the underlying sets have different sizes. 
\end{remark}

\begin{remark}
Theorem~\ref{ratioper} (2) shows that the probability of a scalar polynomial permutation on $\Ut_n(\Fq)$ is independent of $n\ge 2$. By a result of Jiang~\cite{ratio}, this probability also equals that for any finite local ring $R\neq \Fq$ with residue field $\Fq$.
\end{remark}

 For finite local rings, we have the following Corollary~\ref{cor:local-ring}.

\begin{corollary}\label{cor:local-ring}
Let $R$ be a finite commutative local ring { with residue field $R/M=\Fq$ for a maximal ideal $M\ne 0$ of $R$}, and let $n\geq 2$. For $f \in R[x]$, the following are equivalent:
\begin{enumerate}
  \item $f$ is a scalar permutation polynomial on $\Ut_n(R)$;
  \item $f$ is a scalar permutation polynomial on $\TR_n(R)$;
  \item $f$ is a scalar permutation polynomial on $\Lt_n(R)$;
  \item $f$ is a scalar permutation polynomial on $\Ut_n(R)\cup \Lt_n(R)${;}
  
\end{enumerate}
\end{corollary}
\begin{proof}
By Remark~\ref{uperisolower}, Theorem~\ref{trisotr}, and
Corollary~\ref{unionisotr}, the four  sets in (1)--(4)  have the same null ideal. Hence, Corollary~\ref{equivperpol} implies that  $(1)\equiv(2)\equiv(3)\equiv(4)$. 
\end{proof}

\section{Multivariate  closed sets}\label{sec:multi-closed}
To extend the notion of a scalar polynomial function to multivariate polynomials, we have the following difficulty. The polynomials $f(x_1,x_2)=x_1x_2$ and $g(x_1,x_2)=x_2x_1$ are the same. However, they define two different functions on the ring $A$ when $A$ is not commutative. Indeed, we can find two elements  $r_1, r_2\in A$ such that $r_1r_2\ne r_2r_1$. Thus, $f(r_1,r_2)\ne g(r_1,r_2)$.
To avoid such a confusion that can come from different expressions of the same polynomials due to the commutativity of the variables we have the following convention. 
\begin{convention}\label{convforsub}
   Let $k\ge 1$.  We write a monomial of $R[x_1,\ldots,x_k]$  in a standard way, i.e., we write a monomial in the form
   $x^{i_1}_1x^{i_2}_2 \cdots x^{i_k}_k$. More generally, we write a polynomial $f\in R[x_1,\ldots,x_k]$ in the form
   \[f(x_1, x_2, \dots, x_k) = \sum_{i=1}^{m} c_i \, x_1^{a_{i1}} x_2^{a_{i2}} \cdots x_k^{a_{ik}}.\]
   Because of this expression, we consider substitution for the variables, for every $r_1,\ldots,r_k\in A$, to be given by
    \[f(r_1,   \dots, r_k) = \sum_{i=1}^{m} c_i \, r_1^{a_{i1}}   \cdots r_k^{a_{ik}}.\]
    Also, it would be enough to write $f$ as a sum of products of the form $h_1\cdots h_k$, where $h_i\in R[x_i]$ ($i=1,\ldots,k)$.
\end{convention}
Throughout, over a commutative ring $R$, let $M_n(R)$, $\Ut_n(R)$ and $\Lt_n(R)$ stand for the algebra of $n$ by $n$ matrices, the ring of $n$ by $n$ upper triangular  matrices, and the ring of $n$ by $n$ lower triangular  matrices, respectively.

Recall that for a matrix $A=(a_{ij})$, $\Di(A)$ denotes the tuple of diagonal entries of $A$, that is  $\Di(A)= (a_{11},\ldots, a_{nn})$, that is, $\Di(A)$ denotes the tuple of diagonal entries of $A$. Then, one sees easily that if $A_1,\ldots,A_m $ are upper (lower) triangular matrices with $ \Di(A_j)= (a^{(j)}_{1},\ldots,a^{(j)}_{n}) $ for $j=1,\ldots,m$, then $A_1A_2\ldots A_m$ is upper (lower) triangular 
with \[\Di(A_1A_2\ldots A_m)= \Bigl(\prod_{j=1}^{m}a^{(j)}_{1},\ldots,\prod_{j=1}^{m}a^{(j)}_{n}\Bigr). \]
Therefore, since $\Ut_n(R)$  is an $R$-algebra, we generally have the following fact, which we use frequently, explicitly or implicitly, throughout the rest of the paper.

\begin{fact}\label{imageofdiag}
    Let $R$ be a commutative ring, $k\ge 1$ and $f\in R[x_1,\ldots,x_k]$. Then for every $A_1,\ldots, A_k\in \Ut_n(R)$     with $ \Di(A_j)= (a^{(j)}_{1},\ldots,a^{(j)}_{n}) $ for $j=1,\ldots,k$, we have that $f(A_1,\ldots,A_k)\in \Ut_n(R)$  and $$\Di(f(A_1,\ldots,A_k))=(f(a^{(1)}_{1},\ldots,a^{(k)}_{1}),\ldots,f(a^{(1)}_{n},\ldots,a^{(k)}_{n}) ).$$
\end{fact}

Closed subsets with respect to multivariate polynomial evaluations are defined  similarly to the one-variable case. However, in this case, we see that the property of being a closed set with respect to evaluations of multivariate polynomials is equivalent to being a subalgebra. 

\begin{fact}\label{closeisalgebra}
Let $R$ be a commutative ring, $A$  an $R$-algebra and $B$ a nonempty subset of $A$. Then the following statements are equivalent:
\begin{enumerate}
    \item $B$ is an $R$-subalgebra of $A$;
    \item $B$ is closed with respect to $k$-multivariate polynomial evaluations for every $k\ge1$;
    \item $B$ is closed with respect to $k$-multivariate polynomial evaluations for some $k\ge2$. 
\end{enumerate}
\end{fact}
\begin{proof}
    The implication (1) $\Rightarrow$ (2) holds, since $B$ is an $R$-algebra. Also, the implication (2) $\Rightarrow$ (3) is trivial.
    (3) $\Rightarrow$ (1):  Assume that $B$ is closed with respect to $k$-multivariate polynomial evaluations for some $k\ge2$. Then $B$ is closed with respect to the two variable polynomial evaluations. In particular, $B$ is closed with respect to the following polynomials: $x_1+x_2$, $x_1x_2$, $rx$, and $1_R$, where $r$ is an arbitrary element of $R$. But then we see that $a+b,ab, -b,rb, 1_A\in B$  for every $a,b\in B$ and every $r\in R$. Hence, $B$ is an $R$-subalgebra of $A$.
\end{proof}
\begin{remark}
We have seen in Section~\ref{sec:onevariable} that the sets $\Ut_n(R), \Lt_n(R)$ and $\Ut_n(R)\cup \Lt_n(R)$ are closed sets with respect to polynomial evaluations. Also,  by Fact~\ref{closeisalgebra}, $\Ut_n(R)$ and $ \Lt_n(R)$ are closed with respect to $k$-multivariate polynomial evaluations for some $k\ge2$   (being $R$-subalgebras of $M_n(R)$).  However, $\Ut_n(R)\cup \Lt_n(R)$  ($n\ge 2$) is not closed with respect to $k$-multivariate polynomial evaluations for every $k\ge2$. Indeed, the elements $E_{12}\in \Ut_n(R)$ and $E_{21}\in \Lt_n(R)$ are contained in $\Ut_n(R)\cup \Lt_n(R)$, but $E_{12}+E_{21}$ is not an element of $\Ut_n(R)\cup \Lt_n(R)$. This means that neither $\Ut_n(R)\cup \Lt_n(R)$ is an $R$-subalgebra, nor  closed with respect to evaluations via the $k$-multivariate polynomial $x_1+x_2$.
\end{remark}
In view of Fact~\ref{closeisalgebra} and the fact that subalgebras are algebras, we restrict ourselves to scalar multivariate polynomial functions on algebras. Therefore,
with Convention~\ref{convforsub} in mind we give the definitions of scalar polynomial functions, scalar unit-valued polynomial functions, unit-valued polynomials and null polynomials on an $R$-algebra with respect to multivariate polynomials.

\begin{definition}
Let $k\ge1$, let $R$ be a commutative ring, and let $A$ be an $R$-algebra. Then
 $F\colon A^k\longrightarrow A$ is called a (\emph{scalar multivariate}) \emph{polynomial function} if there exists $f\in R[x_1,\ldots,x_k]$ such that $F(r_1,\ldots,r_k)=f(r_1,\ldots,r_k)$ for every $r_1,\ldots,r_k\in A$. In this case, we say that $f$ induces (represents) $F$ and $F$ is induced (represented) by $f$. Furthermore, when   $f(r_1,\ldots,r_k)\in  A^\times$ for every  $r_1,\ldots,r_k\in A$, we call $F$ a (\emph{scalar}) \emph{unit-valued polynomial function} and we call $f$ a unit-valued polynomial on $A$.
\end{definition}

\begin{definition}\label{multinulldef}
Let $k\ge1$, let  $R$ be a commutative ring, and let $A$ be an $R$-algebra. A polynomial $f\in    R[x_1,\ldots,x_k]$ is called a \emph{null polynomial} on $A$ if $f(r_1,\ldots,r_k)=0$ for every $r_1,\ldots,r_k\in A$. We set
 \[N^{(k)}_R(A)=\{f\in   R[x_1,\ldots,x_k]\colon f(r_1,\dots,r_k)=0 \text{ for every }r_1,   \dots, r_k\in A\}.\]
\end{definition}
When $k=1$, we noticed before that $N^{(1)}_R(A)=\NulR{A}$ is always an ideal of $R[x]$. Also,   when $A$ is commutative, it is easy to see that $N^{(k)}_R(A)$ is an ideal of $R[x_1,\ldots,x_k]$ for every $k$. However, showing $N^{(k)}_R(A)$ is an ideal whenever $A$ is a non commutative algebra and $k\ge 2$ is more challenging.
In the following theorem, we show that $N^{(2)}_R(A)$ is always an ideal of $R[x_1,x_2]$ for every non-commutative ring $A$.

\begin{theorem}    
\label{twovariable:ideal}
Let   $R$ be a commutative ring, and $A$ be an $R$-algebra. Then 
$N^{(2)}_R(A)$ is always an ideal of $R[x_1,x_2]$. 
\end{theorem}
\begin{proof}
It is not difficult to see that $N^{(2)}_R(A)$ is an additive group. So, we need only to show that
for every $f\in N^{(2)}_R(A)$ and for $g\in R[x_1,x_2]$ that $fg\in N^{(2)}_R(A)$. But, since $N^{(2)}_R(A)$ is an additive group and $R$ is a commutative ring, we can restrict ourselves to the case $g(x_1,x_2)=x^{m_1}_1x^{m_2}_2$ where $m_1$ and $m_2$ are arbitrary nonnegative integers. So, write $f(x_1, x_2) = \sum_{i=1}^{s} c_i \, x_1^{a_{i1}} x_2^{a_{i2}}$, where $c_1,\ldots,c_s\in R$. 
Hence, \[fg=\Bigl(\sum_{i=1}^{s} c_i x_1^{a_{i1}}x_2^{a_{i2}}\Bigr)x^{m_1}_1x^{m_2}_2=\sum_{i=1}^{s} c_i x_1^{a_{i1}+m_1}x_2^{a_{i2}+m_2}.\]
Thus, for every $b_1,b_2\in A$, since $f$ is a null polynomial on $A$,
\[(fg)(b_1,b_2)=\sum_{i=1}^{s} c_i b_1^{a_{i1}+m_1}b_2^{a_{i2}+m_2}=b_1^{m_1}\Bigl(\sum_{i=1}^{s} c_i b_1^{a_{i1}}b_2^{a_{i2}}\Bigr)b_2^{m_2}=b_1^{m_1}f(b_1,b_2)b_2^{m_2}=0.\]
So, $fg\in N^{(2)}_R(A)$, and therefore $ N^{(2)}_R(A)$ is an ideal of $R[x_1,x_2]$. 
\end{proof}

Motivated by Theorem ~\ref{twovariable:ideal}, we have the following question which we later will answer affirmatively for the algebra of upper triangular matrices over finite fields (see Theorem~\ref{thm:ut-all-n}). 
\begin{question}
Let  $k\ge 3$, let $R$ a commutative ring, and let $A$ be a non-commutative $R$-algebra. Is  
$N^{(k)}_R(A)$  an ideal of $R[x_1,\ldots,x_k]$?
\end{question} 
\begin{remark}
    If we consider null polynomials with coefficients from the non-commutative ring $A$ rather than $R$, then it may happened that $N^{(k)}_A(A)$ is not an ideal (i.e not two sided ideal) of $A[x_1,\ldots,x_k]$. In fact there exists a finite non-commutative ring $A$ such that $N^{(k)}_A(A)$
    is not an ideal of $A[x_1,\ldots,x_k]$ for every $k\ge 1$. For such a ring $A$  it  suffices to see that $N^{(1)}_A(A)$ is not an ideal of $A[x_1]$ since polynomials in one variable are also multivariate-polynomials.
     Therefore, we can take $A$ here to be the finite ring of \cite[Theorem~2.1] {nullcounter}.
\end{remark}
Throughout, we use $ \SF_k(A)$ to denote the set of scalar $k$-multivariate polynomial functions on $A$, with the convention that $ \SF_1(A)= \SF(A)$. Similarly, we use $\SU_k(A)$ to denote the set of scalar $k$-multivariate unit-valued polynomial functions on $A$.

It is not difficult to see that $ \SF_k(A)$ is an additive group with respect to pointwise addition.
In addition, when  $N^{(k)}_R(A)$ is an ideal, we can provide $ \SF_k(A)$ with a multiplication operation. Indeed, pointwise addition together with this multiplication endows $ \SF_k(A)$ with a commutative ring structure.
As in the one-variable case, for $f\in R[x_1,\ldots,x_k]$ we write $[f]_A$ (or simply $[f]$ when $A$ is understood from the context) for the scalar $k$-multivariate polynomial function on $A$ induced by $f$.

\begin{proposition}\label{relationwithqnull}
Let $k\ge 1$, let $R$ be a commutative ring, and let $A$ be an $R$-algebra.    Assume that $N^{(k)}_R(A)$ is an ideal of $R[x_1,\ldots,x_k]$, and define a multiplication $``\cdot"$ on $ \SF_k(A)\colon$
\[F_1\cdot F_2=[fg], \text{ where }f,g\in R[x_1,\ldots,x_k] \text{ such that  } F_1=[f]  \text{ and }F_2=[g].\] Then $(\SF_k(A),+,\cdot)$ is a commutative ring. In this case,
$$(\SF_k(A),+,\cdot)\cong (R[x_1,\ldots,x_k]/N^{(k)}_R(A),+,\cdot).$$
\end{proposition}
\begin{proof}
We have already noticed that $ (\SF_k(A), +)$ is an additive group, where  $``+"$ stands for pointwise addition of functions. Now, we show that $``\cdot"$ is well defined. So, assume that $F_1,F_2\in \SF_k(A)$ are such that 
$F_1=[f]=[f_1]$ and $F_2=[g]=[g_1]$ for some $f,f_1,g,g_1\in R[x_1,\ldots,x_k]$. Then, there exist $h,h_1\in N^{(k)}_R(A) $ such that
$f=f_1+h$ and $g=g_1+h_1$. So, 
\[fg=(f_1+h)(g_1+h_1)=f_1g_1+f_1h_1+hg_1+hh_1\equiv f_1g_1 \pmod{N^{(k)}_R(A)}. \]
Thus, $[fg]=[f_1g_1]$, whence this multiplication is well defined.   Now, commutativity follows from that on $R[x_1,\ldots,x_k]$. Let us check associativity. Let $F_3\in \SF_k(A)$ such that $F_3=[l]$ for some $l\in R[x_1,\ldots,x_k]$. Then, we have 
\[(F_1\cdot F_2)\cdot F_3=[fg]\cdot F_3=[(fg)l]=[f(gl)]=F_1\cdot [gl]=F_1\cdot(F_2\cdot F_3).\]

Also, the constant polynomial $f=1_R$ represents the constant function $1_A$, since by definition  \[f(a_1,\ldots,a_k)=1_R\cdot 1_A=1_A \text{ for every }a_1,\ldots,a_k\in A.\]  Thus,  $\SF_k(A)$ contains the constant function $1_A$, which is the identity element with respect to multiplication. The distributive laws follow directly from those in $R[x_1,\ldots, x_k]$ together with the fact that $[\cdot]$ is additive and multiplicative.

Now, define a map $\psi\colon R[x_1,\ldots,x_k]\longrightarrow \SF_k(A)$, $f\mapsto [f]$. Then, it is evident that $\psi$ is an epimorphism of additive groups. To show $\psi$ is multiplicative, let $f,g\in R[x_1,\ldots,x_k]$ and consider \[\psi(fg)=[fg]=[f]\cdot [g]=\psi(f)\cdot \psi(g).\]
Hence, $\psi$ is a ring epimorphism, and therefore $$(\SF_k(A),+,\cdot)\cong (R[x_1,\ldots,x_k]/\ker \psi,+,\cdot).$$
Finally, \begin{align*}
   \ker\psi &=\{f\in R[x_1,\ldots,x_k]\colon  \psi(f)=[f]=0\}\\
   &=\{f\in R[x_1,\ldots,x_k]\colon  f(a_1,\ldots,a_k)=0_A \text{ for every }a_1,\ldots,a_k\in A\}=N^{(k)}_R(A). 
\end{align*} 
\end{proof} 
The following result is straightforward.
\begin{corollary}\label{isostruck}
Let $R$ be a commutative ring, let $A_1$ and $A_2$ be $R$-algebras, and let
$k\ge 2$. Assume that $N^{(k)}_R{(A_1)}=N^{(k)}_R{(A_2)}$ and that $ N^{(k)}_R{(A_1)}$ is an ideal of $R[x_1,\ldots,x_k]$.
  Then\textup{:}
\begin{enumerate}
\item $(\SF_k(A_1),+,\cdot)\cong(\SF_k(A_2),+,\cdot)$;
\item $\SF_k(A_1)^\times\cong\SF_k(A_2)^\times$.
\end{enumerate}
\end{corollary} 

\begin{proposition}\label{isostrct}
     Let  $k \ge 1$, let  $R$ be a commutative ring, and let $A_1$ and  $A_2$   be $R$-algebras. Assume that $N^{(k)}_R(A_1)=N^{(k)}_R(A_2)$, and  $N^{(k)}_R(A_1)$ is an ideal of $R[x_1,\ldots,x_k]$. Then, for every $1\le i\le k $,
     \begin{enumerate}
        \item  $N^{(i)}_R(A_1)=N^{(i)}_R(A_2)$;
         \item  $N^{(i)}_R(A_1)$ is an ideal of $R[x_1,\ldots,x_i]$;
         \item $\SF_i(A_1)\cong \SF_i(A_2)$.
     \end{enumerate}
\end{proposition}
\begin{proof}
   Without loss of generality  we may assume that $k\ge 2$. Now, (3)   follows from Proposition~\ref{relationwithqnull} and statements (1) and (2).  To prove (1) and (2), we assume that $i<k$ since when $i=k$ the statements hold by assumption. We prove (1). Let $f\in N^{(i)}_R(A_1)$. Then $f\in N^{(k)}_R(A_1)$, since the null polynomial $f$  in $i$ variables  on $A_1$ is  also a null polynomial in $k$ variables for every $k\ge i$. Hence, $f\in N^{(k)}_R(A_2)$ since by assumption $N^{(k)}_R(A_1)=N^{(k)}_R(A_2)$. Thus, $f(a_1,\ldots, a_i)=0$ for every $a_1,\ldots, a_i\in A_2$, and therefore $f\in N^{(i)}_R(A_2)$. This shows $N^{(i)}_R(A_1)\subseteq N^{(i)}_R(A_2)$. The other inclusion is similar.  
   Finally, we show that $N^{(i)}_R(A_1)$ is an ideal of $R[x_1,\ldots,x_i]$. It is clear that $N^{(i)}_R(A_1)$ is an additive group.  Now, if $f\in N^{(i)}_R(A_1) $ and $g\in R[x_1,\ldots,x_i]$ are arbitrary, then $h=gf\in R[x_1,\ldots,x_i]$. Also, since $N^{(k)}_R(A_1)$ is an ideal of $R[x_1,\ldots,x_k]$ and $f\in N^{(k)}_R(A_1)$, we have $ h\in N^{(k)}_R(A_1)$.  Hence, $h(a_1,\ldots, a_i)=0$ for every $a_1,\ldots, a_i\in A_1$. Therefore, $h=gf\in N^{(i)}_R(A_1)$.
   \end{proof}

\section{Scalar multivariate  polynomial functions and dual numbers}\label{sec:multi}

In this section, we generalize the main results of Section~\ref{sec:onevariable} involving scalar polynomial functions of the set $\Ut_n(\Fq)$ to several variables. In particular, we determine the multivariate-null ideal  of the upper triangular matrices $\Ut_n(\Fq)$. Then, we give a canonical representation of  scalar $k$-multivariate polynomial functions on  $\Ut_n(\Fq)$ and obtain an explicit counting formula.  Furthermore, we show that the same results are valid for the ring $\DU_n(\Fq)$ whenever $1\le n\le q+1$.

Recall from Definition~\ref{multinulldef} that $\Nulk{k}{\Fq}{\Ut_n(\Fq)}$ stands for the set of (scalar) $k$-multivariate null polynomials on $\Ut_n(\Fq)$, that is,
\[\Nulk{k}{\Fq}{\Ut_n(\Fq)}\;= \{f \in \Fq[x_1,\ldots, x_k]\;|\;f(A_1, \ldots, A_k)=0\;\text{for every}\;A_1, \ldots, A_k \in \Ut_n(\Fq)\}.\]

Throughout this section, we write
$\mathcal{I}=(x_1^q-x_1,\ldots,x_k^q-x_k)\subseteq\Fq[x_1,\ldots,x_k]$
and $g_i =x_i^q-x_i$. Since $a^q=a$ for every $a\in\Fq$, the ideal $\mathcal{I}$ is precisely the \emph{vanishing ideal} of $\Fq^k$, that is, the set of polynomials that vanish at every point of $\Fq^k$.

Recall the Hasse derivatives, which replace ordinary derivatives over fields of positive characteristic. For a multi-index $\alpha=(\alpha_1,\ldots,\alpha_k)\in\N^k$ we write $|\alpha|=\alpha_1+\cdots+\alpha_k$ and $\bold{x}^\alpha=x_1^{\alpha_1}\cdots x_k^{\alpha_k}$. The \emph{Hasse derivative} $D^{(\alpha)}$ is the $\Fq$-linear operator on $\Fq[x_1,\ldots,x_k]$ defined on monomials by
\[
D^{(\alpha)}\bold{x}^{\beta}=\binom{\beta}{\alpha}\bold{x}^{\beta-\alpha}
=\prod_{l=1}^{k}\binom{\beta_l}{\alpha_l}\,x_l^{\beta_l-\alpha_l},
\]
with the convention that $\binom{\beta_l}{\alpha_l}=0$ when $\alpha_l>\beta_l$. Unlike the ordinary derivative, $D^{(\alpha)}$ need not vanish in positive characteristic; for instance $D^{(j)}\bold{x}^q=\binom{q}{j}\bold{x}^{q-j}$ is generally nonzero, whereas the ordinary $j$-th derivative of $\bold{x}^q$ vanishes. These operators satisfy the \emph{Hasse--Taylor expansion}; for every $\bold{a}\in\Fq^k$,
\[
f(\bold{x})=\sum_{\alpha} D^{(\alpha)}f(\bold{a})\,(\bold{x}-\bold{a})^{\alpha},
\]
and the \emph{Hasse product rule} (a generalized Leibniz rule); for $f_1,\ldots,f_m\in\Fq[x_1,\ldots,x_k]$,
\[
D^{(\alpha)}(f_1\cdots f_m)=\sum_{\alpha_1+\cdots+\alpha_m=\alpha}\;
\prod_{l=1}^{m}D^{(\alpha_l)}f_l.
\]

The following Lemma~\ref{lem:hasse-power} is proved by induction on $m$ using the Hasse product rule.

\begin{lemma}\label{lem:hasse-power}
Let $f\in\Fq[x_1,\ldots,x_k]$ and let $m\ge 1$ be an integer. Then $f\in\mathcal{I}^m$ if and only if $D^{(\alpha)}f\in\mathcal{I}$ for every multi-index $\alpha$ with $|\alpha|\le m-1$.
\end{lemma}
\begin{proof}
We prove this by induction on $m$.

For the case $m=1$, there is nothing to prove since the only multi-index with $|\alpha|\le 0$ is $\alpha=0$, for which $D^{(0)}f=f$. Now, let $m\geq 2$ and assume that the equivalence holds for $m-1$; we prove it for $m$.
Let $f\in\mathcal{I}^m$. Since $\mathcal{I}^m\subseteq\mathcal{I}^{m-1}$, the induction hypothesis gives $D^{(\alpha)}f\in\mathcal{I}$ for $|\alpha|\le m-2$. It remains to show the case $|\alpha|=m-1$. Since $D^{(\alpha)}$ is linear, we may assume $f=f_1\cdots f_m$ with every $f_1, \ldots f_m \in\mathcal{I}$. The Hasse product rule gives
\[
D^{(\alpha)}(f_1\cdots f_m)
=\sum_{\alpha_1+\cdots+\alpha_m=\alpha}\;\prod_{l=1}^{m}D^{(\alpha_l)}f_l
=\sum_{\alpha_1+\cdots+\alpha_m=\alpha}
D^{(\alpha_1)}f_1\,D^{(\alpha_2)}f_2\cdots D^{(\alpha_m)}f_m ,
\]
In each term we have $|\alpha_1|+\cdots+|\alpha_m|=|\alpha|=m-1$, so at least one $\alpha_l$ must be zero by the pigeonhole principle. For that index, $D^{(\alpha_l)}f_l=D^{(0)}f_l=f_l \in \mathcal{I}$. As $\mathcal{I}$ is an ideal, every term therefore lies in $\mathcal{I}$, and so does their sum. Hence $D^{(\alpha)}f\in\mathcal{I}$. Conversely, let $D^{(\alpha)}f\in\mathcal{I}$ for all $|\alpha|\le m-1$. Fix a point $\bold{a}=(a_1,\ldots, a_k)\in\Fq^k$ and let $M_\bold{a}=(x_1-a_1,\ldots,x_k-a_k)$ be the maximal ideal of polynomials vanishing at $\bold{a}$. The Hasse--Taylor expansion of $f$ around $\bold{a}$ is
\[
f(\bold{x})=\sum_{\alpha} D^{(\alpha)}f(\bold{a})\,(\bold{x}-\bold{a})^{\alpha}.
\]
By assumption $D^{(\alpha)}f(\bold{a})=0$ for every $|\alpha|\le m-1$, so all terms of total degree $\le m-1$ vanish. Only terms with $(\bold{x}-\bold{a})^{\alpha}$ of degree $\ge m$ are not zero, and each such term lies in the ideal $M_\bold{a}^{\,m}$. Therefore $f\in M_\bold{a}^{\,m}$. As $\bold{a}$ was arbitrary,
\begin{equation}\label{finters}
    f\in\bigcap_{\bold{a}\in\Fq^k} M_\bold{a}^{\,m}.
\end{equation}

Recall that  two distinct maximal ideals are comaximal (coprime)  and their $m$-th powers as well (see, for example,~\cite[Proposition~1.16]{Attiah}). So, if $\bold{a}\ne \bold{b}$, they differ in some coordinate, say $a_i\ne b_i$. Then $(x_i-a_i)\in M_\bold{a}\setminus M_\bold{b}$. Hence, the ideals $M_\bold{a}$ and $ M_\bold{b}$ are comaximal (being distinct maximal ideals). Thus, the ideals $\{M_\bold{a}^m\}_{\bold{a}\in\Fq^k}$ are pairwise comaximal for every $m\ge 1$.  Therefore, by the Chinese Remainder Theorem (see also~\cite[Proposition~1.10]{Attiah}),  $\bigcap_{\bold{a}\in\Fq^k}M_\bold{a}^{\,m}=\prod_{\bold{a}\in\Fq^k}M_\bold{a}^{\,m}$ for every $m\ge 1$. Since the ring $\Fq[x_1, \ldots, x_k]$ is commutative,  
$\prod_{\bold{a}}M_\bold{a}^{\,m}=\Bigl(\prod_{\bold{a}}M_\bold{a}\Bigr)^{m}=\mathcal{I}^m$. Combining these with Equation~(\ref{finters}) yields
$f\in\bigcap_{\bold{a}\in\Fq^k}M_\bold{a}^{\,m}=\mathcal{I}^m,$
which completes the proof.

\end{proof}
\begin{lemma}\label{uniqrepovf}
  Let $\Fq$ be a finite field. Then every function $F\colon \Fq^k\longrightarrow \Fq$ is uniquely represented  by a polynomial $f\in \Fq[x_1,\ldots,x_k]$, where the degree of $f$ in every variable does not exceed $q-1$. 
\end{lemma}
\begin{proof}
  Let $F\colon \Fq^k\longrightarrow \Fq$. Then, it is not hard to see that the polynomial \[
f(x_1, \dots, x_k) = \sum_{(a_1, \dots, a_k) \in \mathbb{F}_q^k} F(a_1, \dots, a_k) \prod_{i=1}^k \left( 1 - (x_i - a_i)^{q-1} \right),
\] represents $F$ and satisfies the degree condition. 
Also, the number of all  functions $F\colon \Fq^k\longrightarrow \Fq$ is $q^{q^k}$. To end the proof, we need only show that the number of all polynomials in which the degree in each variable is at most $q-1$ is $q^{q^k}$. Now, the number of all monomials that meet the degree condition is $q^k$. Therefore, the number of all  polynomials $f\in\Fq[x_1,\ldots, x_k]$ of degree $\le q-1$ in each variable corresponds to the number of all $q^k$-tuples with entries in $\Fq$. Clearly, this number is $q^{q^k}$.
\end{proof}

\begin{lemma}\label{lem:homog-vanish}
Let $f\in\Fq[x_1,\ldots,x_k]$ be homogeneous of degree $j$ with $0\le j\le q$. If $f(a_1,\ldots,a_k)=0$ for all $(a_1,\ldots,a_k)\in\Fq^k$, then $f=0$.
\end{lemma}
\begin{proof}
We claim that the degree of $f$     in each variable less than $q$, and therefore   $f=0$ by Lemma~\ref{uniqrepovf}. The claim is obvious when $j<q$. So, we may assume that $j=q$. Then 
suppose, for contradiction, that the degree of $f$ in $x_i$ is equal to $q$ for some $1\le i\le k$. Since $f$ is a homogeneous polynomial of degree $q$, the only monomial in which $x_i$ appears with power $q$ is $x_i^q$ itself, with some coefficient $a\in\Fq$. Write $f=h+a\,x_i^q$, where $h$ is homogeneous of degree $q$ and the degree of $h$ in $x_i$ is at most $q-1$. Evaluating at $e_i=(0,\ldots,0,1,0,\ldots,0)$ (with $1$ in coordinate $i$) gives $
0=f(e_i)=h(e_i)+a\cdot 1^q=h(e_i)+a$.
Since every monomial of $h$ has degree $q$ and the degree of $x_i$ is at most $q-1$,  at least one other variable $x_l$ ($l\ne i$) appears with power $\ge 1$. Hence $h(e_i)=0$, giving $a=0$, contradicting the assumption that the degree of $f$ in $x_i$ is $q$. Therefore, the degree of $f$ in every variable is at most $q-1$. 
\end{proof}

\begin{proposition}\label{prop:Inincl}
For all $n\ge 1$ and $k\ge 1$,
\[
\mathcal{I}^n\subseteq\Nulk{k}{\Fq}{\Ut_n(\Fq)} .
\]
\end{proposition}
\begin{proof}
Let $\mathcal{N}$ be the set of all \emph{strictly} upper triangular matrices in $\Ut_n(\Fq)$, then $\mathcal{N}^n=0$. Since $\mathcal{I}^n$ is spanned by the product of monomials with generators of $\mathcal{I}^n$ over $\Fq$, we consider a polynomial of the form
\[
f=x_1^{\beta_1}g_1^{n_1}\,x_2^{\beta_2}g_2^{n_2}\cdots x_k^{\beta_k}g_k^{n_k},
\qquad n_1+\cdots+n_k\ge n,
\]
with $\beta_i\ge 0$.
Therefore, by Convention~\ref{convforsub}, its value at $(A_1,\ldots,A_k)\in\Ut_n(\Fq)^k$ is
\[
f(A_1,\ldots,A_k)=A_1^{\beta_1}g_1(A_1)^{n_1}\,A_2^{\beta_2}g_2(A_2)^{n_2}\cdots A_k^{\beta_k}g_k(A_k)^{n_k}.
\]
For each $i$, the diagonal entries of $g_i(A_i)=A_i^q-A_i$ are $a_{ll}^q-a_{ll}=0$ (since $a_{ll}\in\Fq$), so $g_i(A_i)\in\mathcal{N}$. Since $\mathcal{N}$ is a two sided ideal of $\Ut_n(\Fq)$,
$A_i^{\beta_i}g_i(A_i)^{n_i}\in \mathcal{N}^{n_i}$ for $i=1,\ldots,k$. Thus, $f(A_1,\ldots,A_k)$ is contained in $\mathcal{N}^{n_1+ ...+n_k}\subseteq\mathcal{N}^n=0$. Hence $f(A_1,\ldots,A_k)=0$, and the inclusion $\mathcal{I}^n\subseteq \Nulk{k}{\Fq}{\Ut_n(\Fq)}$ follows by linearity.
\end{proof}

Recall that the elementary matrix $E_{ij}$ is with a $1$ in position $(i,j)$ and zeros elsewhere, and its multiplication rule is defined as
$E_{ij}E_{kl}=\delta_{jk}\,E_{il}$.

We can consider $E_{ij}$ as an \emph{arrow} from node $i$ to $j$, and two arrows compose into a single arrow $i\to l$ exactly when the head of the first  arrow is the tail of the second ($j=k$), and otherwise their product is $0$. The idea is the path interpretation of matrix entries used by Frisch~\cite{frischpolytri}. The $(1,s+1)$ entry of a product of such arrow matrices counts the directed paths from node $1$ to node $s+1$ obtained by composing the factors in the given order. We use this idea in  Lemma~\ref{lem:corner}, for each variable we choose a nilpotent matrix that moves a fixed number of steps up the superdiagonal; then only one path remains from node $1$ to $s+1$, leaving a single Hasse derivative in one entry.

\begin{lemma}\label{lem:corner}
Let $n\ge 1$ and $k\ge 1$, let $\bold{a}=(a_1,\ldots,a_k)\in\Fq^k$, and let
$\beta=(\beta_1,\ldots,\beta_k)\in\N^k$ with $|\beta|=s\le n-1$. Then there
exist matrices $A_1,\ldots,A_k\in\Ut_n(\Fq)$, each $A_i$ having all diagonal
entries equal to $a_i$, such that for every $f\in\Fq[x_1,\ldots,x_k]$,
\[
\bigl(f(A_1,\ldots,A_k)\bigr)_{1,\,s+1}=D^{(\beta)}f(\bold{a}).
\]
\end{lemma}
\begin{proof}
Let $|\beta|=s$ denote the number of arrows in the path of $1\to2\to\cdots\to s+1$. Now we distribute these arrows to variables, $\beta=(\beta_1, \ldots, \beta_k)$  the $\beta_1$ arrows to $x_1$, the $\beta_2$ to
$x_2$, and so on. 
Writing $E_{j,j+1}$ for the arrow $j\to j+1$, let $N_i$ be the sum of the
$\beta_i$ arrows handed to $x_i$, and set $A_i=a_iI_n+N_i$ for $A_i\in \Ut_n(\Fq)$. Thus each $A_i$ is upper triangular with all diagonal entries $a_i$, and together the $N_i$ gives single path $1\to2\to\cdots\to s+1$, each variable denotes a consecutive way of $\beta_i$ steps.

Now, separate the indices $1,2,\ldots,s+1$ into consecutive blocks, the $i$-th block running from $B_i$ to $B_{i+1}$, where
$B_1=1$, and $B_{i+1}=B_i+\beta_i$ for $(1\le i\le k)$,
so that $B_i=1+\beta_1+\cdots+\beta_{i-1}$ is the node at which the steps of $x_i$ begin, and $B_{k+1}=s+1$. Then $N_i$ is written as
\[
N_i=\sum_{j=B_i}^{B_{i+1}-1}E_{j,j+1}\in\Ut_n(\Fq)
\qquad(\text{so } N_i=0 \text{ when } \beta_i=0).
\]
Let $f\in\Fq[x_1,\ldots,x_k]$. By the Hasse--Taylor expansion and Convention~\ref{convforsub},
\[
f(A_1,\ldots,A_k)=\sum_{\alpha\in\N^k}D^{(\alpha)}f(\bold{a})\,
N_1^{\alpha_1}N_2^{\alpha_2}\cdots N_k^{\alpha_k}.
\]
Since $E_{ij}E_{kl}=E_{il}$ and $E_{ij}E_{kl}=0$ for $j\ne k$, the product $N_1^{\alpha_1}\cdots N_k^{\alpha_k}$ is the sum of all $E_{j_0,j_{|\alpha|}}$ over the chains $j_0<j_1<\cdots<j_{|\alpha|}$ with $j_{t+1}=j_t+1$, where the first $\alpha_1$ steps lie in $[B_1,B_2]$, the next $\alpha_2$ steps lie in $[B_2,B_3]$, and so on. A chain contributes to the $(1,s+1)$ entry only if $j_0=1$ and $j_{|\alpha|}=s+1$. Let such a chain start at $j_0=1=B_1$. Its first $\alpha_1$ steps lie in $[B_1,B_2]$, so $\alpha_1\le\beta_1$ and $j_{\alpha_1}=1+\alpha_1$. If $\alpha_1<\beta_1$, then $j_{\alpha_1}<B_2$, so no further step is possible and the chain ends at $1+\alpha_1<s+1$. Hence $\alpha_1=\beta_1$, and the chain continues from $B_2$. Repeating the argument gives $\alpha_i=\beta_i$ for all $i$. Thus the $(1,s+1)$ entry of $N_1^{\alpha_1}\cdots N_k^{\alpha_k}$ is $0$ for $\alpha\ne\beta$, while for $\alpha=\beta$ the chain $1\to 2\to\cdots\to s+1$ is the only one from $1$ to $s+1$, so this entry is $1$. Therefore
\[
\bigl(f(A_1,\ldots,A_k)\bigr)_{1,\,s+1}=\sum_{\alpha\in\N^k}D^{(\alpha)}f(\bold{a})\,\delta_{\alpha,\beta}=D^{(\beta)}f(\bold{a}).\qedhere
\]
\end{proof}

\begin{theorem}\label{thm:ut-all-n}
For all $n\ge 1$ and $k\ge 1$,
\[
\Nulk{k}{\Fq}{\Ut_n(\Fq)}=\mathcal{I}^n .
\]
\end{theorem}

\begin{proof}
The part $\mathcal{I}^n\subseteq\Nulk{k}{\Fq}{\Ut_n(\Fq)}$ is
Proposition~\ref{prop:Inincl}. Conversely, take
$f\in\Nulk{k}{\Fq}{\Ut_n(\Fq)}$ and fix any point $\bold{a}\in\Fq^k$ and any
multi-index $\beta$ with $|\beta|\le n-1$. By Lemma~\ref{lem:corner} we may
choose $A_1,\ldots,A_k\in\Ut_n(\Fq)$ whose evaluation gives $D^{(\beta)}f(\bold{a})$
in the $(1,|\beta|+1)$-entry of $f(A_1,\ldots,A_k)$. But $f$ is null on
$\Ut_n(\Fq)$, so $f(A_1,\ldots,A_k)=0$ and that entry is $0$; hence
$D^{(\beta)}f(\bold{a})=0$. As $\bold{a}$ and $\beta$ were arbitrary (with $|\beta|\le n-1$),
every Hasse derivative of $f$ of order at most $n-1$ vanishes on $\Fq^k$, and
Lemma~\ref{lem:hasse-power} gives $f\in\mathcal{I}^n$.
\end{proof}

\begin{lemma}\label{lem:onevar-hasse}
Let $n\ge 1$ and let $f\in\Nulk{k}{\Fq}{\DU_n(\Fq)}$. Then for every point $\bold{a}=(a_1,\ldots,a_k)\in\Fq^k$, every coordinate $l\in\{1,\ldots,k\}$, and every integer $s$ with $0\le s\le n-1$, one has
\[
D^{(s\,e_l)}f(\bold{a})=0,
\]
where $e_l=(0,\ldots,0,1,0,\ldots,0)$ is the standard basis vector with a $1$ in coordinate $l$.
\end{lemma}

\begin{proof}
Fix a point $\bold{a}=(a_1, \cdots, a_k)\in\Fq^k$ and a coordinate $l\in\{1,\ldots,k\}$. We write $e_l=(0,\cdots 0,1,0,\cdots,0)$ with a $1$ in coordinate $l$ and $0$ elsewhere, so that $s\cdot e_l=(0,\ldots,0,s,0,\ldots,0)$ has $s$ in coordinate $l$. Substitute $r_l=a_l+t$ in the $l$-th coordinate and $r_i=a_i$ in the remaining coordinates, so that $\bold{r}=(r_1, \ldots, r_k)\in \DU_n(\Fq)^k$. Then $r_l-a_l=t$, while $r_i-a_i=0$ for every $i\ne l$, so for a multi-index $\beta=(\beta_1,\ldots,\beta_k)$ the corresponding monomial in the Hasse--Taylor expansion is
\[
(\bold{r}-\bold{a})^{\beta}=\prod_{i=1}^{k}(r_i-a_i)^{\beta_i}
=(r_l-a_l)^{\beta_l}\prod_{i\ne l}(r_i-a_i)^{\beta_i}
=t^{\beta_l}\prod_{i\ne l}0^{\beta_i}.
\]
Hence $(\bold{r}-\bold{a})^{\beta}=0$ unless $\beta$ is nonzero only in coordinate $l$, that is, unless $\beta=s\cdot e_l$ with $s=\beta_l$. This case gives $(\bold{r}-\bold{a})^{\beta}=t^{s}$. Substituting into $f(\bold{x})=\sum_{\beta}D^{(\beta)}f(\bold{a})(\bold{x}-\bold{a})^{\beta}$ gives
\[
f(a_1,\ldots,a_l+t,\ldots,a_k)=\sum_{s\ge 0}D^{(s\cdot e_l)}f(\bold{a})\,t^{s}.
\]
Since $t^n=0$ in $\DU_n(\Fq)$, the terms with $s\ge n$ vanish. Since $f\in\Nulk{k}{\Fq}{\DU_n(\Fq)}$ the left hand side is $0$. Therefore, we have only
\[
0=f(a_1,\ldots,a_l+t,\ldots,a_k)=\sum_{s=0}^{n-1}D^{(s\cdot e_l)}f(\bold{a})\,t^{s}.
\] 
As $\{1,t,\ldots,t^{n-1}\}$ is a basis for $\DU_n(\Fq)$ over $\Fq$, the coefficient of each power of $t$ vanishes, that is, $D^{(s\cdot e_l)}f(\bold{a})=0$ for all $0\leq s \leq n-1$.
\end{proof}

\begin{theorem}\label{thm:multinull}
For $ n\leq q+1$ and $k\ge 2$,
\[
\Nulk{k}{\Fq}{\DU_n(\Fq)}
\;=\;
\Nulk{k}{\Fq}{\Ut_n(\Fq)}
\;=\;
\mathcal{I}^n,
\]
where $\DU_n(\Fq)=\Fq[t]/(t^n)$ is the generalized dual numbers ring of order $n$ over $\Fq$. 
\end{theorem}

\begin{proof}
Results from Theorem~\ref{thm:ut-all-n} and Proposition~\ref{dualistr} gives
\begin{equation}\label{eq:chain}
\mathcal{I}^n=\Nulk{k}{\Fq}{\Ut_n(\Fq)}\subseteq\Nulk{k}{\Fq}{\DU_n(\Fq)} .
\end{equation}
Hence it remains only to prove that
\begin{equation}\label{eq:dunull-in-In}
\Nulk{k}{\Fq}{\DU_n(\Fq)}\subseteq\mathcal{I}^n\qquad(n\le q+1),
\end{equation}
for then all three sets in \eqref{eq:chain} coincide.

Let $f\in\Nulk{k}{\Fq}{\DU_n(\Fq)}$. By Lemma~\ref{lem:hasse-power} with $m=n$, the inclusion $f\in\mathcal{I}^n$ is equivalent to
\begin{equation}\label{eq:Dvan}
D^{(\beta)}f(\bold{a})=0
\qquad\text{for all }|\beta|\le n-1\text{ and all }\bold{a}\in\Fq^k.
\end{equation}
Fix a point $\bold{a}=(a_1,\ldots,a_k)\in\Fq^k$ and an integer $j$ with $0\le j\le n-1$. We show that all Hasse derivatives of order $j$ vanish at $\bold{a}$. For multi indices supported on a single coordinate $\beta=s\,e_l$ is Lemma~\ref{lem:onevar-hasse}. For an arbitrary multi-index we have the following.

Substitute $r_i=a_i+c_i t$ in every coordinate, where $\bold{c}=(c_1,\ldots,c_k)\in\Fq^k$ is arbitrary. For each $i$, we have $r_i-a_i=c_i t$, so for $\beta=(\beta_1,\ldots,\beta_k)$ the corresponding monomial of the Hasse--Taylor expansion is
\[
(\bold{r}-\bold{a})^{\beta}=\prod_{i=1}^{k}(c_i t)^{\beta_i}
=\Bigl(\prod_{i=1}^{k}c_i^{\beta_i}\Bigr)t^{\beta_1+\cdots+\beta_k}=\bold{c}^{\beta}\,t^{|\beta|},
\]
where $\bold{c}^{\beta}=c_1^{\beta_1}\cdots c_k^{\beta_k}$. Substituting into $f(\bold{x})=\sum_{\beta}D^{(\beta)}f(\bold{a})(\bold{x}-\bold{a})^{\beta}$ gives
\[
f(a_1+c_1t,\ldots,a_k+c_kt)=\sum_{\beta}D^{(\beta)}f(\bold{a})\,\bold{c}^{\beta}\,t^{|\beta|}.
\] Since $t^n=0$, every monomial $t^{|\beta|}$ with $|\beta|\ge n$ is zero, so only the terms those with $|\beta|\le n-1$ remains. Now, notice that the power of $t$ depends only on the size $|\beta|$, not on $\beta$ itself, so several multi indices may contribute to the same power $t^j$ (for instance, in two variables $(2,0)$, $(1,1)$ and $(0,2)$ all give $t^2$). We therefore collect the terms according to the power of $t$, for each $j$ with $0\le j\le n-1$, the terms with $|\beta|=j$ all containing the factor $t^j$, and writing them together gives
\[
0=f(a_1+c_1t,\ldots,a_k+c_kt)
=\sum_{|\beta|\le n-1}D^{(\beta)}f(\bold{a})\,\bold{c}^{\beta}\,t^{|\beta|}
=\sum_{j=0}^{n-1}\Bigl(\sum_{|\beta|=j}D^{(\beta)}f(\bold{a})\,\bold{c}^{\beta}\Bigr)t^{j}.
\]
Since $\{1,t,\ldots,t^{n-1}\}$ is an $\Fq$-basis of $\DU_n(\Fq)$, the vanishing of the left-hand side gives the coefficient of every power of $t$ to be zero. Therefore, 
\[
P_j(\bold{c})=\sum_{|\beta|=j}D^{(\beta)}f(\bold{a})\,\bold{c}^{\beta}=0\qquad\text{for all }\bold{c}\in\Fq^k \quad(j=0,\ldots,n-1).
\]
Now $P_j$ is homogeneous of degree $j$ with $j\le n-1\le q$, so by Lemma~\ref{lem:homog-vanish} we conclude $P_j=0$, that is, $D^{(\beta)}f(\bold{a})=0$ for every $\beta$ with $|\beta|=j$ and $j=0,\ldots,n-1$. As $\bold{a}$ was arbitrary, \eqref{eq:Dvan} holds, and hence $f\in\mathcal{I}^n$ by Lemma~\ref{lem:hasse-power}.

\end{proof}

\begin{remark}\label{rem:k1} 
Note that the case $k=1$ has been covered in Section~\ref{sec:onevariable} where we have seen that \[\Nul{\Fq}{\Ut_n(\Fq)}= \Nul{\Fq}{\DU_n(\Fq)}
=((x^q-x)^n) \text{ for every } n\ge 1.\]
Furthermore, the analogue of  the results were proved for $\Ut_n(\Fq)$ are valid for $\DU_n(\Fq)$ in the case of one variable (see for example, Corollary~\ref{duallikeupper}).
\end{remark}

\begin{proposition}\label{prop:sharp}
Let $k\geq 2$, $n\geq q+2$, $g_1=x_1^q-x_1$, $g_2=x_2^q-x_2$ and $m=n-q-2$. Then
\[
f=g_1^m\bigl(g_1^qg_2-g_1g_2^q\bigr)\in \Nulk{k}{\Fq}{\DU_n(\Fq)}\setminus\mathcal{I}^n .
\]
In particular, $\Nulk{k}{\Fq}{\DU_n(\Fq)}\neq\Nulk{k}{\Fq}{\Ut_n(\Fq)}$.
\end{proposition}

\begin{proof}
Let $(r_1,\ldots,r_k)\in\DU_n(\Fq)^k$. Since $r_1\equiv\bar r_1\pmod{(t)}$ for some $\bar r_1\in\Fq$ and $\bar r_1^{\,q}=\bar r_1$, we have $g_1(r_1)=r_1^q-r_1\in(t)$. Write $g_1(r_1)=\sum_{i\ge1}a_it^i$ and, similarly, $g_2(r_2)=\sum_{j\ge1}b_jt^j$ with $a_i,b_j\in\Fq$. Then $a_i^q=a_i$, $b_j^q=b_j$, we get $g_1(r_1)^q=\sum_{i\ge1}a_it^{qi}$ and $g_2(r_2)^q=\sum_{j\ge1}b_jt^{qj}$. Hence
\[
g_1(r_1)^qg_2(r_2)-g_1(r_1)g_2(r_2)^q=\sum_{\substack{i,j\ge 1 \\ i \neq j}}a_ib_j\bigl(t^{qi+j}-t^{i+qj}\bigr)\in(t^{q+2}),
\]
since the terms with $i=j$ cancel and, for $i\ne j$, both exponents are at least $q+2$. As $\DU_n(\Fq)$ is commutative and $g_1(r_1)^m\in(t^m)$, we obtain $f(r_1,\ldots,r_k)\in(t^{m+q+2})=(t^n)=0$. Thus, $f$ is null on $\DU_n(\Fq)$.
On the other hand, $\mathcal{I}^n\subseteq(x_1,\ldots,x_k)^n$, so no nonzero element of $\mathcal{I}^n$ has a homogeneous component of degree less than $n$. Since the lowest homogeneous components of $g_1$, $g_1^q$, $g_2$ and $g_2^q$ are $-x_1$, $-x_1^q$, $-x_2$ and $-x_2^q$, respectively, the lowest homogeneous component of $f$ is $(-1)^mx_1^m(x_1^qx_2-x_1x_2^q)\ne 0$, which has degree $m+q+1=n-1$. Hence $f\notin\mathcal{I}^n$. The last assertion follows since $\Nulk{k}{\Fq}{\Ut_n(\Fq)}=\mathcal{I}^n$ by Theorem~\ref{thm:ut-all-n}.
\end{proof}

Together with Theorem~\ref{thm:multinull}, Proposition~\ref{prop:sharp} shows that for $k\ge 2$ the null ideals of $\DU_n(\Fq)$ and $\Ut_n(\Fq)$ in $k$ variables coincide if and only if $n\le q+1$.

As a consequence of Theorem~\ref{thm:multinull} and Proposition~\ref{isostrct} we have the following result 
\begin{corollary}\label{rem:null-coincide}
    Let $n \le q+1$ and $k\ge 2$. Then 
    \begin{enumerate}
        \item $(\SF_k(\Ut_n(\Fq)),+,\cdot)\cong(\SF_k(\DU_n(\Fq)),+,\cdot)$;
        \item $\SF_k(\Ut_n(\Fq))^\times \cong \SF_k(\DU_n(\Fq))^\times$.
    \end{enumerate}
\end{corollary}

Recall that an ideal $I$ of $R[x_1,\cdots,x_k]$, where $R$ is commutative, is called a full ideal whenever $f\in I$ and $g_1,\ldots, g_k\in R[x_1,\ldots,x_k]$, we have that $f(g_1,\ldots, g_k)\in I$ (see ~\cite{Nobauerfull,Maxfullideal}).  Then, it is not hard to see that $\Nulk{k}{R}{B}$ is a full ideal for every $k$ when $B$ is commutative ring (see the proof of the forthcoming corollary). More generally, by Equation~\ref{composcal}, one see easily that $\NulR{C}$ is a full ideal for every closed subset $C$ of an arbitrary $R$-algebra $A$. Hence, in particular, $\NulR{\Ut_n(\Fq)}$ is a full ideal for every $n\ge 1$. In the following, we show that $\Nulk{k}{\Fq}{\Ut_n(\Fq)}$ is always a full ideal.

\begin{corollary}\label{fullidealpro}
  Let $n,k\ge 1 $ and set $A=\Fq[x_1,\ldots,x_k]/\Nulk{k}{\Fq}{\Ut_n(\Fq)}$. Then the following statements hold
  \begin{enumerate}
      \item  $\Nulk{k}{\Fq}{\Ut_n(\Fq)}$ is a full ideal;
      \item $\Nulk{k}{\Fq}{A}=\Nulk{k}{\Fq}{\Ut_n(\Fq)}$;
     \item $\SF_{k}(A)\cong A$.
  \end{enumerate}
 .  
\end{corollary}
\begin{proof}
(1) We have noticed before that $\NulR{\Ut_n(\Fq)}
$ is a full ideal of $\Fq[x_1]$ for every $n\ge 1$. So, we assume that $k\ge 2$. 
Also, assume that $1\le n\le q+1$
Then consider $f\in \Nulk{k}{\Fq}{\Ut_n(\Fq)}$ and let $h_1,\ldots, h_k\in \Fq[x_1,\ldots,x_k]$. Put $h=f(h_1,\ldots, h_k)$. We show that $h\in \Nulk{k}{\Fq}{\Ut_n(\Fq)}$. By Theorem~\ref{thm:multinull}, $ \Nulk{k}{\Fq}{\DU_n(\Fq)}=\Nulk{k}{\Fq}{\Ut_n(\Fq)}$. Hence, $f\in \Nulk{k}{\Fq}{\DU_n(\Fq)}$. Thus, for every $r_1,\ldots, r_k\in \DU_n(\Fq)$ since $\DU_n(\Fq)$ is a commutative ring,
\[h(r_1,\ldots, r_k)=f(h_1(r_1,\ldots, r_k),\ldots,h_k(r_1,\ldots, r_k))=0. \]
Therefore, $h\in \Nulk{k}{\Fq}{\DU_n(\Fq)}$.

  We have just seen that  the claim holds for $1\le n\le q+1$. So, we proceed by induction. Assume that the claim is true for some $n\ge q+1$.  Consider $f\in \Nulk{k}{\Fq}{\Ut_{n+1}(\Fq)}$, and let $h_1,\ldots,h_k\in \Fq[x_1,\ldots,x_k]$. By Theorem~\ref{thm:ut-all-n}, $\Nulk{k}{\Fq}{\Ut_{n+1}(\Fq)}=\mathcal{I}^{n+1}$, and hence there exist  $f_1,\ldots,f_l\in \mathcal{I}$ and $w_1,\ldots,w_l\in \mathcal{I}^n$ such that $f=\sum\limits_{i=1}^{l}f_iw_i$. Then, by the first part of the proof and induction hypothesis, 
$f_i(h_1,\ldots,h_k)\in \mathcal{I}$ and $w_i(h_1,\ldots,h_k)\in \mathcal{I}^n$ for  $i=1,\ldots,l$. Therefore,
\[f(h_1,\ldots,h_k)=\sum\limits_{i=1}^{l}f_i(h_1,\ldots,h_k)w_i(h_1,\ldots,h_k)\in \mathcal{I}^{n+1}.\]
(2) Let $f\in \Nulk{k}{\Fq}{A}$. Then $f(\bar{x_1},\ldots,\bar{x_k})=0 \mod \Nulk{k}{\Fq}{\Ut_n(\Fq)}$, where $\bar{g}$ stands for $g+\Nulk{k}{\Fq}{\Ut_n(\Fq)}$ whenever $g\in \Fq[x_1,\ldots,x_k]$. Thus,
$f({x_1},\ldots,{x_k}) \in \Nulk{k}{\Fq}{\Ut_n(\Fq)}$, and therefore $\Nulk{k}{\Fq}{A}\subseteq \Nulk{k}{\Fq}{\Ut_n(\Fq)}$. Conversely, assume that $f\in  \Nulk{k}{\Fq}{\Ut_n(\Fq)}$. Since $\Nulk{k}{\Fq}{\Ut_n(\Fq)}$ is a full ideal (by (1)), we have that $f(w_1,\ldots,w_k)\in  \Nulk{k}{\Fq}{\Ut_n(\Fq)}$ for every $w_1,\ldots,w_k\in \Fq[x_1,\ldots,x_k]$. But, this implies that $f(\bar{w_1},\ldots,\bar{w_k})=0 \mod \Nulk{k}{\Fq}{\Ut_n(\Fq)}$ for every $\bar{w_1},\ldots,\bar{w_k}\in A$. Hence, $f\in \Nulk{k}{\Fq}{A}$. This shows the other inclusion.

(3) Follows from (2) and Proposition~\ref{relationwithqnull}.
\end{proof}
Next we obtain canonical representations of multivariate scalar polynomial functions. Before doing so we need some preparation. First, we recall that the set of monomials in $k$-variables is totally ordered with the lexicographical order   (see, for example, ~\cite{Grobnerbas}). Then every polynomial $g\in K[x_1,\ldots,x_k]$, where $K$ stands for an arbitrary field, can be written uniquely as $g=\sum_{i=1}^{l}a_im_i$, where the monomials have the following ordering $m_l<m_{l-1}<\cdots<m_1$ and $a_i\ne 0$ for $i=1,\ldots, l$. In addition, the leading monomial of $g$ is defined to be $Lm(g)=m_1$, while the leading term of $g$ is $Lt(g)=Lc(g)Lm(g)=a_1m_1$, where $Lc(g)$ stands for the leading  coefficient of $g$. For an ideal $I\ne 0$ of $R[x_1,\ldots,x_k]$, the ideal of leading monomials of $I$, $L(I)$, is defined to be the ideal generated by the set $\{Lt(g)\colon g\in I\}$. Then, a  finite  set $\{w_1,\ldots, w_m\}$ of generators of $I$ is  a Gr\"{o}bner basis of $I$ whenever $\{Lt(w_1),\ldots, Lt(w_m)\}$ generates $L(I)$. Also, we recall the definition of the $S$-polynomials, where the $S$-polynomial of any nonzero polynomials $g,h$ is given by:
\[S(g,h)=\frac{lcm(Lm(g),Lm(h))}{Lt(g)}g-\frac{lcm(Lm(g),Lm(h))}{Lt(h)}h.\] The $S$-polynomials area of great interest because, a subset   $G= \{w_1,\ldots, w_m\}\subseteq I$ is a Gr\"{o}bner basis of $I$ if and only if $S(w_i,w_j)\rightarrow_{G} 0$  for $i\ne j$, where the notation $h\rightarrow_{G} 0$ means
$h=h_1w_1+\cdots+h_mw_m$ with $h_1,\ldots, h_m\in K[x_1,\ldots,x_k]$ and $Lm (h_iw_i)\le Lm(h)$ when $h_i\ne 0$ (for details we refer the reader to ~\cite{Grobner2}).

We need the following result.
\begin{lemma}\cite[Proposition 4, Ch 2, Sec 9]{Grobner2}~\label{primemoni}
Let $G$ be a finite subset of $K[x_1,\ldots,x_k]$. If $f,g\in G$ such that their leading monomials are relatively prime then $S(f,g)\rightarrow_{G} 0$.
    \end{lemma}
    \begin{lemma}~\label{newgbasis}
        Let $I=(w_1,\ldots,w_n)$ and be $J=(h_1,\ldots,h_m)$ be ideals of $K[x_1,\ldots, x_k]$ with $\{w_1,\ldots,w_n\}$ being a Gr\"{o}bner basis of $I$. Assume that for $i\ne j$ whenever $gcd(Lm(h_i),Lm(h_j))\ne 1$, there exists a polynomial $f_{i,j}\in K[x_1,\ldots,x_k]$  such that \begin{enumerate}
            \item $h_i=f_{i,j}w_r$, $h_j=f_{i,j}w_s$ for some $1\le r,s\le n$, and
           \item $f_{i,j}w_t\in \{h_1,\ldots,h_m\} $ for every $t$.
        \end{enumerate}
         Then $\{h_1,\ldots,h_m\} $ is a Gr\"{o}bner basis of $J$. 
    \end{lemma}
    \begin{proof}
        Let $i\ne j$. If $gcd(Lm(h_i),Lm(h_j))= 1$, then $S(h_i,h_j)\rightarrow_{G} 0$ by Lemma~\ref{primemoni}. Otherwise, by assumption, $h_i=f_{i,j}w_r$, $h_j=f_{i,j}w_s$ for some $1\le r,s\le n$.  We have, by the definition of $S$-polynomials
\begin{equation}\label{Sidentity}  S(h_i,h_j)=S(f_{i,j}w_r,f_{i,j}w_s)= a_{i,j}f_{i,j}S(w_r,w_s), \text{ where }a_{i,j}=Lc(f_{i,j})^{-1}. 
\end{equation}        
    Since $\{w_1,\ldots,w_n\}$ is  Gr\"{o}bner basis of $I$,  $S(w_r,w_s)\rightarrow_{G} 0$. Equivalently, \[S(w_r,w_s)=l_1w_1+\cdots+l_nw_m \text{ for }l_1,\ldots,l_n\in K[x_1,\ldots,x_k]\]
    with $Lm(S(w_r,w_s))\ge Lm(l_iw_i)$, whenever $l_i\ne 0$. This together with Equation ~(\ref{Sidentity}) gives
    \begin{align*}
     S(h_i,h_j) &=a_{i,j}l_1f_{i,j}w_1+\cdots+a_{i,j}l_nf_{i,j}w_m \\  
&= a_{i,j}l_1h_{i_1}+\cdots+a_{i,j}l_nh_{i_m} \text{ by assumption (2)}.
    \end{align*}
    Also, \begin{align*}
        Lm(S(h_i,h_j)) &=Lm(a_{i,j} f_{i,j})Lm(S(w_r,w_s))\ge Lm(a_{i,j}f_{i,j}) Lm(l_tw_t)\\
        &= Lm(a_{i,j}l_t)Lm(h_{i_t})=Lm(a_{i,j}l_th_{i_t}) \text{ when } a_{i,j}l_t\ne 0.
    \end{align*}
    Therefore, $S(h_i,h_j)\rightarrow_{G} 0$ for every $i\ne j$.
    
    \end{proof}
\begin{proposition}\label{Gbasis}
    Let $\mathcal{I}=(x_1^q-x_1,\ldots,x_k^q-x_k)\subseteq\Fq[x_1,\ldots,x_k]$. Then, for every $n\ge 1$, the set
    $G_n=\{(x_1^q-x_1)^{n_1}\cdots (x_k^q-x_k)^{n_k}\colon n_1+\cdots+n_k=n\}$ is a reduced  Gr\"{o}bner basis of $\mathcal{I}^n$.
\end{proposition}
\begin{proof}
    Without loss of generality we may assume that $k>1$. It is obvious that $G_n$ is a finite subset of $\mathcal{I}^n$ that generates $\mathcal{I}^n$ for every $n\ge 1$. Then, when $n=1$, applying Lemma~\ref{primemoni} to all two distinct   elements  $f,g$ of $ G_1$ gives $S(f,g)\rightarrow_{G_1} 0$. Thus, $G_1$ is a
    Gr\"{o}bner basis of $\mathcal{I}$. Now, assume that $G_n$ is a
    Gr\"{o}bner basis of $\mathcal{I}^n$ for  some $n\ge 1$ and consider two different elements $f,g\in  G_{n+1}$. Then, $f=(x_1^q-x_1)^{n_1}\cdots (x_k^q-x_k)^{n_k}$ and $g=(x_1^q-x_1)^{m_1}\cdots (x_k^q-x_k)^{m_k}$ with $n_1+\cdots+n_k=m_1+\cdots+m_k=n+1$ and $n_j\ne m_j$ for some $1\le j\le k$. If $gcd(Lm(f),Lm(g))=1$, then $S(f,g)\rightarrow_{G_{n+1}} 0$ by Lemma~\ref{primemoni}. Otherwise, there exists $x_i$ for $1\le i\le k $ such that $x_i\mid gcd(Lm(f),Lm(g))$. Thus, $n_i,m_i\ge 1$, whence $f=(x^q_i-x_i)f_1$ and $g=(x^q_i-x_i)g_1$, where $f_1=(x_1^q-x_1)^{n_1}\cdots(x_i^q-x_i)^{n_i-1}\cdots (x_k^q-x_k)^{n_k}$ and $g_1=(x_1^q-x_1)^{m_1}\cdots(x_i^q-x_i)^{m_i-1}\cdots (x_k^q-x_k)^{m_k}$. 
     Since $n_1+\cdots+(n_i-1)+\cdots+n_k=m_1+\cdots+(m_i-1)+\cdots+m_k=n$, $f_1,g_1\in G_n$. Also, it is not hard to see that $(x^q_i-x_i)h\in G_{n+1}$ for every $h\in G_n$. Thus, $S(f,g)\rightarrow_{G_{n+1}} 0$ by Lemma~\ref{newgbasis}, and therefore $G_{n+1}$ is a Gr\"{o}bner basis of $\mathcal{I}^{n+1}$.

     Now, fix $n\ge 1$. To show $G_n$ is reduced, since $Lc(f)=1$ for every $f\in G_n$, we need only show that the monomials of every element $f$ of $G_n$ is not divisible by $Lm(g)$ for every $g\in G_n\setminus\{f\}$. Let $f=(x_1^q-x_1)^{n_1}\cdots  (x_k^q-x_k)^{n_k}\in G_n$. Then, $Lm(f)=x_1^{n_1q}\cdots x_k^{n_kq}$ with $n_1+\cdots+n_k=n$. Also, by construction, if $m=x_1^{a_1}\cdots x_k^{a_k}$ is a monomial of $f$, then $a_i\le n_iq$ for $i=1,\ldots,k$. Hence, $m\mid Lm(f)$. Thus, to end the proof it is sufficient to show $Lm(g)\nmid Lm(f)$ for $g\in G_n\setminus\{f\}$. This clearly holds when $n=1$, so we may assume $n>1$. Then consider $g=(x_1^q-x_1)^{m_1}\cdots (x_k^q-x_k)^{m_k}\in G_n\setminus\{f\}$. Thus, $Lm(g)=x_1^{m_1q}\cdots x_k^{m_kq}$ and $m_1+\cdots+m_k= n_1+\cdots+n_k=n$ with $m_i\ne n_i$ for some $1\le i\le k$ (since $f\ne g$). Also, let $r$ be the minimal number such that $m_r\ne n_r$ with $m_i= n_i$ for $i<r$.
Then, $m_r+\cdots+m_k= n_r+\cdots+n_k$, which implies that $r<k$ since $m_r\ne n_r$. If $m_r> n_r$, then $x_r^{m_rq}\nmid x_r^{n_rq}$. Hence, $Lm(g)\nmid Lm(f)$ and we finished. On the other hand, if $m_r< n_r$, then, since $m_r+\cdots+m_k= n_r+\cdots+n_k$ we should have $m_s> n_s$ for some $r<s\le k$. But this again implies $Lm(g)\nmid Lm(f)$.
\end{proof}
We need the following result from~\cite{Grobnerbas}
\begin{lemma}\cite[Proposition 15]{Grobnerbas}~\label{basisofqoutient}
Let $I$ be an ideal of $K[x_1,\ldots,x_k] $. Then the monomials outside the ideal $L(I)$ form a $K$-basis of $K[x_1,\ldots,x_k]/I$. 
\end{lemma}
\begin{theorem}\label{cor:multicount}
    Let $\Fq$ be a finite field and let $n,k\ge1$. Then every  scalar $k$-multivariate polynomial function on $\Ut_n(\Fq)$ is uniquely represented  by a polynomial
    \begin{equation}\label{canoreps}
        f=\sum \limits_{\substack{ 0\le r_1,\ldots, r_k<q \\n_1+\cdots + n_k\le n-1 }}a_{(\bold{r},\bold{n})} x_1^{n_1q+r_1} \cdots x_k^{n_kq+r_k}=\sum_{r_1=0}^{q-1}\cdots \sum_{r_k=0}^{q-1}\, \sum_{n_1+\cdots+ n_k\le n-1}a_{(\bold{r},\bold{n})}x_1^{n_1q+r_1}x_2^{n_2q+r_2}\cdots x_k^{n_kq+r_k}, \end{equation}
   where $a_{(\bold{r},\bold{n})}\in\Fq$, $\bold{r}=(r_1,\ldots,r_k)$ and $\bold{n}=(n_1,\ldots,n_k)$. Furthermore, we have that \\ $|\SF_k(\Ut_n(\Fq))|=q^{\,q^k\binom{k+n-1}{k}}$.
\end{theorem}
\begin{proof}
By Theorem~\ref{thm:ut-all-n} and Proposition~\ref{relationwithqnull}, $\SF_k(\Ut_n(\Fq))\cong\Fq[x_1,\ldots,x_k]/\mathcal{I}^n$. Then, 
   Consider the set $A$ of all  monomials of the form \begin{equation}\label{genmonm}
       x_1^{n_1q+r_1}x_2^{n_2q+r_2}\cdots x_k^{n_kq+r_k}, \text{ where }0\le r_1,\ldots, r_k<q \text{ and }n_1+\cdots + n_k\le n-1.  
   \end{equation}
   We claim that $A$ is $\Fq$-basis of  $\Fq[x_1,\ldots,x_k]/\mathcal{I}^n$. Thus, by the claim, every $F\in \SF_k(\Ut_n(\Fq))$ is uniquely represented by a polynomial of the form  ~(\ref{canoreps}). Furthermore, the number of all monomials of the form (\ref{genmonm}) is $q^k$ times the number of all non-negative integers $n_1,\ldots,n_k$ whose sum does not exceed $n-1$, which is $q^k\binom{k+n-1}{k}$. Thus, the number of polynomials of expression~(\ref{canoreps}) is $q^{\,q^k\binom{k+n-1}{k}}$, that is, $|\SF_k(\Ut_n(\Fq))|=q^{\,q^k\binom{k+n-1}{k}}$.
  
   Next, we show the claim.
   By Proposition~\ref{Gbasis}, the set $G_n=\{(x_1^q-x_1)^{n_1}\cdots (x_k^q-x_k)^{n_k}\colon n_1+\cdots+n_k=n\}$ is a Gr\"{o}bner basis of $\mathcal{I}^{n}$. Hence, the set $\bar{G}_n=\{x_1^{n_1q} \cdots x_k^{qn_k}\colon n_1+\cdots+n_k=n\}$ is a   basis of the ideal $L(\mathcal{I}^{n})$. Thus, in view of Lemma~\ref{basisofqoutient}, we need only show that the set $A$ is just the set of all monomials that are not in $L(\mathcal{I}^{n})$. Now, let $m=x_1^{a_1} \cdots x_k^{a_k}$ be an arbitrary monomial. By the Euclidean division, $a_i=b_iq+s_i$  with $s_i<q$ for $i=1,\ldots,k$. Then, there are only two cases. The first case is $b_1+\cdots+b_k\ge n$, and hence $m\notin A$. Also, in this case, one can argue as in the proof of Proposition~\ref{Gbasis} to show the existence of non-negative integers $n_i \le b_i$ for $i=1,\ldots,k $ with $n_1+\cdots+n_k = n$. Thus, $x_1^{n_1q} \cdots x_k^{n_kq}\mid m$, from which we conclude $m\in L(\mathcal{I}^{n})$. The second case is $b_1+\cdots+b_k< n$, which is equivalent to say $m\in A$. We show that $m\notin L(\mathcal{I}^{n})$.  Assume to the contrary that  $m\in L(\mathcal{I}^{n})$. Since $L(\mathcal{I}^{n})$ a monomial ideal, there is a monomial $m_1\in \bar{G}_n$ such that    $m_1\mid m$ with $m_1=x_1^{n_1q} \cdots x_k^{qn_k}$ and $n_1+\cdots+n_k=n$. Thus, $n_iq\le b_iq+s_i$ for $i=1,\ldots,k$ since $m=x_1^{b_1q+s_1} \cdots x_k^{b_kq+s_k}$. Hence, since $s_i< q$, $n_i\le b_i$ for $i=1,\ldots,k$. Therefore, $n=n_1+\cdots+n_k\le b_1+\cdots+b_k<n$, which is a contradiction. Thus, $m\notin  L(\mathcal{I}^{n})$.
   Therefore, $A$  consists of all monomials outside $L(\mathcal{I}^{n})$. 
   
\end{proof}

Combining Theorem~\ref{thm:multinull}, Proposition~\ref{isostrct} and Theorem~\ref{cor:multicount} we have  the following similar result for the ring $\DU_n(\Fq)$.
\begin{proposition}\label{count}
   Let  $k\ge 2$ and $1\le n\le q+1$. Then every scalar $k$-multivariate  polynomial function on $\DU_n(\Fq)$ is uniquely represented  by a polynomial $f$ of the form (\ref{canoreps}).
     Furthermore, we have $|\SF_k(\DU_n(\Fq))|=q^{\,q^k\binom{k+n-1}{k}}$.
\end{proposition}

\section{Scalar unit-valued polynomial functions on triangular matrices}\label{sec:unit}
In this section, we investigate scalar unit-valued polynomial functions on triangular matrices over finite fields, not only in one variable but also in several variables. 
\begin{lemma}\label{unitvalbasic}
Let $k\ge 1$, let $R$ be a commutative ring,  and let  $f\in R[x_1,\ldots,x_k]$. Then $f$ is a unit-valued polynomial on $R$ if and only if $f$ is a unit-valued polynomial on $\Ut_n(R)$ for every $n>1$.
\end{lemma}
\begin{proof}
First, assume that $f$ is a unit-valued polynomial on $R$ and let $n>1$ be arbitrary.
Let $A_j\in \Ut_n(R)$ with $\Di(A_j)=(a^{(j)}_{11},\ldots,a^{(j)}_{nn})$ for $j=1,\ldots,k$.
Since $$\Di(f(A_1,\ldots,A_k))=(f(a^{(1)}_{11},\ldots,a^{(k)}_{11}),\ldots,f(a^{(1)}_{nn},\ldots,a^{(k)}_{nn})),$$ the matrix $f(A_1,\ldots,A_k)$ is a unit (invertible) iff $\prod_{i=1}^{n}f(a^{(1)}_{ii},\ldots,a^{(k)}_{ii})$  is a unit in  $R$. Then $\prod_{i=1}^{n}f(a^{(1)}_{ii},\ldots,a^{(k)}_{ii})$ is a unit iff  $f(a^{(1)}_{ii},\ldots,a^{(k)}_{ii})$ is a unit in $R$ for each $i=1,\ldots,n$. But $f(a^{(1)}_{ii},\ldots,a^{(k)}_{ii})$ is a unit for $i=1,\ldots,n$ by assumption. Hence, $f$ is a unit-valued polynomial on $\Ut_n(R)$ for every $n>1$. 
Conversely, assume that $f$ is a unit-valued polynomial on $\Ut_n(R)$ for every $n>1$. Fix an $n$ and let $r_1,\ldots,r_k\in R$. Then the scalar matrices $r_1I_n,\ldots,r_kI_n\in \Ut_n(R)$. Hence,   $f(r_1I_n,\ldots,r_kI_n)=f(r_1,\ldots,r_k)I_n$ is a unit in $\Ut_n(R)$. Therefore, $f(r_1,\ldots,r_k)$ is a unit in $R$.
\end{proof}

\begin{theorem}\label{equivunit}
Let $R$ be a commutative local ring with residue field $\mathbb{F}$, and let $f\in R[x_1,\ldots,x_k]$. Then the following statements are equivalent:
\begin{enumerate}
    \item $f$ is a unit-valued polynomial on $R$;
    \item $\bar{f}$ is a unit-valued polynomial on $\mathbb{F}$;
    \item $f$ is a unit-valued polynomial on $\Ut_n(R)$ for every $n\ge 1$;
    \item $f$ is a unit-valued polynomial on $\Ut_n(R)$ for some $n\ge 1$;
     \item $\bar{f}$ is a unit-valued polynomial on $\Ut_n(\mathbb{F})$ for every $n\ge 1$;
     \item $\bar{f}$ is a unit-valued polynomial on $\Ut_n(\mathbb{F})$ for some $n\ge 1$.
\end{enumerate}
\end{theorem}

\begin{proof}
 The equivalence    (1)$\equiv$ (2) follows from the fact that in a commutative local ring with residue field $\mathbb{F}$: an element $r\in R$  is a unit in $R$ if and only if $r\mod M$ is a unit 
   in  $\mathbb{F}$, where $M$ is the unique maximal ideal of $R$. 

 The equivalences (1) $\equiv$ (3) and (2) $\equiv$ (5) follow by Lemma~\ref{unitvalbasic}. 

The implications(1) $\Rightarrow$ (4) and (2) $\Rightarrow$ (6) are immediate.  

The implications (4) $\Rightarrow$ (1) and (6) $\Rightarrow$ (2)  are similar to the converse direction in the proof of Lemma~\ref{unitvalbasic}.
\end{proof}
\begin{example}
Let $f=(x_1^q-x_1)+\cdots+(x_k^q-x_k)+1 $. Then $f$ is a unit-valued on $\Fq$ since $f$  maps $\Fq^k$ to $1$. Furthermore, by Theorem~\ref{equivunit}, $f$  is a unit-valued polynomial on $\Ut_n(\Fq)$ and $\Ut_n(R)$ for every local commutative ring $R$ with residue field $\Fq$ and every $n\ge 1$. 
\end{example}
\begin{remark}
\begin{enumerate}
    \item 

Theorem~\ref{equivunit} fails for $M_n(R)$ when $n>1$ over a commutative local ring $R$. For instance, take $R=\mathbb{F}[x]/(x^2)$, where $\mathbb{F}$ is either the real numbers $\mathbb{R}$ or the field $\mathbb{F}_3$ of $3$ elements. Then $R$ is a commutative local ring with residue field $\mathbb{F}$. The polynomial $f(x)=x^2+1$ is a unit-valued polynomial on $R$, but for 
\[A=\begin{pmatrix}
0 & \cdots & 0 &1 \\
\vdots & \ddots & 1 & \vdots \\
0 & 1 & \ddots & 0 \\
-1 & 0 & \cdots & 0
\end{pmatrix}\!\in  M_n(R),\] one computes \[f(A)=\begin{pmatrix}
-1 & 0 & \cdots & 0 \\
0 &1 & \ddots & \vdots \\
\vdots & \ddots & \ddots & 0 \\
0 & \cdots & 0 & -1
\end{pmatrix}+I_n=\begin{pmatrix}
0 & 0 & \cdots & 0 \\
0 &2 & \ddots & \vdots \\
\vdots & \ddots & \ddots & 0 \\
0 & \cdots & 0 & 0
\end{pmatrix}\not\in M_n(R)^\times.\]

\item For $k\ge 2$, the analogue of Theorem~\ref{equivunit} for the set $\TR_n(R)$ is wrong. For example, if $R$ is  the real numbers $\mathbb{R}$ or the finite field $\mathbb{F}_7$, the polynomial $f(x_1,x_2)=(x_1-x_2)^2+1$ is unit-valued on $\mathbb{R}$. Then, keeping in mind Convention~\ref{convforsub}, we have \[f(\frac{1}{\sqrt{2}}E_{1n},\frac{1}{\sqrt{2}}E_{n1})=(\frac{1}{\sqrt{2}}E_{1n})^2-2(\frac{1}{\sqrt{2}}E_{1n}\frac{1}{\sqrt{2}}E_{n1})+(\frac{1}{\sqrt{2}}E_{n1})^2+I_n=I_n-E_{11}\not\in M_n(\mathbb{R})^\times,\]
with the matrices $\frac{1}{\sqrt{2}}E_{1n},\frac{1}{\sqrt{2}} E_{n1} \in \TR_n(R)$ (take $\sqrt{2}=3$ in $\mathbb{F}_7$), where $E_{ij}$ is the elementary matrix with all zero entries except for the entry in position $i,j$, which is $1$. Evidently, $f$ is a unit-valued polynomial on $R$. However, $f$ is not unit-valued on $\TR_n(R)$.  

\end{enumerate}

\end{remark}
\begin{remark}\label{unitforcor}
    Let $\mathbb{F}$ be algebraically closed field. Since every non-constant polynomial $f\in \mathbb{F}[x]$ has a root in $\mathbb{F}$, every unit-polynomial on $\mathbb{F}$ is a non-zero constant. Thus, $\SU(\mathbb{F})=\SF(\mathbb{F})^\times\cong \mathbb{F}^\times=\mathbb{F}\setminus\{0\}$. Therefore, by Theorem~\ref{equivunit}, we have that $\SU(\Ut_n(\mathbb{F}))=\SF(\Ut_n(\mathbb{F}))^\times\cong \mathbb{F}^\times=\mathbb{F}\setminus\{0\}$ for every $n\ge 1 $.  Furthermore, the assertion (6)  of Corollary~\ref{equivperpol}  is still valid on $\Ut_j(\mathbb{F})$ and $\Ut_l(\mathbb{F})$ for every $j\ne l$.
\end{remark}
Next we give a one variable analogue of Theorem~\ref{equivunit} for the set of triangularisable matrices $\TR_n(R)$.

\begin{proposition}\label{prop:unit-tr-onevar}
Let $R$ be a commutative local ring with residue field $\mathbb{F}$, and let $f\in R[x]$. The following statements are equivalent:
\begin{enumerate}
\item $f$ is a unit-valued polynomial on $R$;
\item $\bar{f}$ is a unit-valued polynomial on $\mathbb{F}$;
\item $f$ is a unit-valued polynomial on $\TR_n(R)$ for every $n\ge 1$;
\item $f$ is a unit-valued polynomial on $\TR_n(R)$ for some $n\ge 1$;
\item $\bar{f}$ is a unit-valued polynomial on $\TR_n(\mathbb{F})$ for every $n\ge 1$;
\item $\bar{f}$ is a unit-valued polynomial on $\TR_n(\mathbb{F})$ for some $n\ge 1$.
\end{enumerate}
\end{proposition}

\begin{proof}
We prove that (1) $\equiv$ (3); the remaining equivalences follow by arguments similar to those in Theorem~\ref{equivunit}.

Assume  that $f$ is unit-valued on $R$, and let $n>1$. Now, if $A\in \TR_n(R)$, then $A=C^{-1}B C$ for some triangular matrix $B$ (we may assume that $B\in \Ut_n(R)$)  and some invertible matrix 
$C\in M_n(R)$. Then $f(A)=C^{-1}f(B) C$ with $f(B)\in  \Ut_n(R)$. Thus,  $f(A)$ is invertible iff $f(B)$ is invertible. So, if $\Di (B)= (b_{11},\ldots,b_{nn})$, then $\Di (f(B))= (f(b_{11}),\ldots,f(b_{nn}))$ and hence $f(B)$ is invertible iff      $f(b_{ii})$ is a unit for each $i=1,\ldots,n$. But then the conclusion follows from the unit-valued assumption of $f$ on $R$. The implication (3) $\Rightarrow $ (1) is clear.
\end{proof}

Recall that $\SF_k(\Ut_n(R))$ stands for the set of scalar polynomial functions in $k$ variables. For a finite commutative local ring with residue field $\Fq$, we will show that the probability of a scalar unit-valued polynomial function in $\SF_k(\Ut_n(R))$ is not  affected by the matrix size $n$ and depends only on $q$ and $k$. The following theorem is obtained by Al-Maktry~\cite{Hakimon} for the case $n=1$.

\begin{theorem}[{\cite[Theorem~4.17]{Hakimon}}]\label{uniratio1}
Let $R$ be a finite local ring with residue field $\Fq$, and let $k\ge1$. Then \[ \frac{|\SF_k(\Ut_1(R))^\times|}{|\SF_k(\Ut_1(R))|}=\frac{(q-1)^{q^k}}{q^{q^k}}.\]
\end{theorem} 
Recall that    $\SU_k(\Ut_n(R))$ denotes the set of scalar $k$-multivariate unit-valued polynomial functions on $\Ut_n(R)$. The ratio in the following theorem is a ratio of \emph{cardinalities of function sets}; its proof uses only the counting of these sets and the map $\psi$ below, and therefore does not require any ring structure on $\SF_k$. 

\begin{theorem}\label{uniratio}
Let $R$ be a finite local ring with residue field $\Fq$, and let $k,n\ge1$. Then \[ \frac{|\SU_k(\Ut_n(R))|}{|\SF_k(\Ut_n(R))|}
= \frac{(q-1)^{q^k}}{q^{q^k}}.\]
\end{theorem}
\begin{proof}
By Theorem~\ref{uniratio1} it suffices to show that the following relation holds  for each $n>1$

  \[ \frac{|\SU_k(Ut_n(R))|}{|\mathcal{SF}_k(Ut_n(R))|}=\frac{|\mathcal{SF}_k(Ut_1(R))^\times|}{|\mathcal{SF}_k(Ut_1(R))|}. \] Define a map \[\psi\colon \SF_k(\Ut_n(R))\longrightarrow \SF_k(\Ut_1(R)), \; F\mapsto \psi(F),\] where $\psi(F)$ is the function induced on $R$ itself by a polynomial $f \in R[x_1, \ldots, x_k]$ representing $F$. This is well defined: if $f$ and $f_1$ both represent $F$ on $\Ut_n(R)$, then they agree on the scalar matrices $r_1I_n,\ldots,r_kI_n$ ($r_i\in R$), and since $f(r_1I_n,\ldots,r_kI_n)=f(r_1,\ldots,r_k)I_n$, it follows that $f$ and $f_1$ induce the same function on $R$. The map $\psi$ is clearly an additive homomorphism, and it is surjective since any polynomial representing a function on $R$ also represents one on $\Ut_n(R)$. By the first isomorphism theorem,
\begin{equation}\label{eq1}
|\SF_k(\Ut_n(R))|=|\SF_k(\Ut_1(R))|\,|\ker\psi|.
\end{equation}
By Theorem~\ref{equivunit}, $\psi$ maps unit-valued polynomial functions to unit-valued polynomial functions surjectively, and also the preimage of a unit-valued polynomial function  contains only unit-valued polynomial functions. Therefore,
    \[\psi(\SU_k(\Ut_n(R)))=\SU_k(\Ut_1(R))=\SF_k(\Ut_1(R))^\times,\]
    and \[\psi^{-1}(\SF_k(\Ut_1(R))^\times)=\SU_k(\Ut_n(R)).\] 
Now, if $G\in \SF_k(\Ut_1(R))$, then 
    $|\psi^{-1}(G)|=|\ker\psi|.$
Therefore, \begin{equation}\label{eq2}
     |\SU_k(\Ut_n(R))|=\Bigl|\bigcup_{G\in \SF_k(\Ut_1(R))^\times} \psi^{-1}(G)\Bigr|=|\ker\psi|\, |\SF_k(\Ut_1(R))^\times|. 
\end{equation}
The result follows from Equations~\eqref{eq1} and~\eqref{eq2}.   
\end{proof}

\begin{corollary}\label{sc:unit onevariable}
The number of scalar unit-valued polynomial functions in one variable on $\Ut_n(\Fq)$ is
\[|\SU_1(\Ut_n(\Fq))|=(q-1)^q\,q^{(n-1)q}.\]
\end{corollary}

\begin{corollary}\label{cor:unitcount}
For  all $n\ge 1$ and $k\ge 1$,
\[
|\SU_k(\Ut_n(\Fq))|=(q-1)^{q^k}\,q^{\,q^k\left(\binom{k+n-1}{k}-1\right)}.
\]
\end{corollary}
\begin{proof}
By Theorem~\ref{cor:multicount}, $|\SF_k(\Ut_n(\Fq))|=q^{\,q^k\binom{k+n-1}{k}}$, and by Theorem~\ref{uniratio} the proportion of scalar unit-valued polynomial functions  in the set  $\SF_k(\Ut_n(\Fq))$ is $(q-1)^{q^k}/q^{q^k}$. Multiplying gives $|\SU_k(\Ut_n(\Fq))|=(q-1)^{q^k}q^{\,q^k(\binom{k+n-1}{k}-1)}$.
\end{proof}
Another consequence of Theorem~\ref{uniratio} is given in the following result.

\begin{corollary}\label{invertibleisunitval}
    Let $ n,k\ge 1$ and let $A=\Fq[x_1, \ldots,x_k]/\Nulk{k}{\Fq}{\Ut_n(\Fq)}$. For a polynomial $f\in \Fq[x_1,\ldots, x_k]$ the following statements are equivalent:
    \begin{enumerate}
    \item $[f]_{\Fq}\in \mathcal{SU}_k(\Fq)$;
        \item $[f]_{\Fq}\in\SF_k(\Fq)^\times$;
        \item $[f]_{A}\in \mathcal{SU}_k(A)$;
        \item $[f]_{A}\in\SF_k(A)^\times$;
        \item $[f]_{\Ut_n(\Fq)}\in \mathcal{SU}_k(\Ut_n(\Fq))$;
        \item $[f]_{\Ut_n(\Fq)}\in\SF_k(\Ut_n(\Fq))^\times$.
        
        \end{enumerate}
        In particular, we have that
        \begin{enumerate}[label=(\alph*)]
            \item $\mathcal{SU}_k(A)=\SF_k(A)^\times$;
              \item$\mathcal{SU}_k(\Ut_n(\Fq))=\SF_k(\Ut_n(\Fq))^\times$
           
    \end{enumerate}
\end{corollary}
\begin{proof}
 (3)$\equiv$ (4) Since  $A$ is commutative, multiplication on $\mathcal{SU}_k(A)$ is just pointwise multiplication. Hence,  $[f]_{A}\in \mathcal{SU}_k(A)$ if and only if $f(r_1,\ldots, r_k)\in A^\times $ for every $r_1,\ldots, r_k\in A$ if and only if $[f]_{A}\in \SF_k(A)^\times$. This also shows that $\mathcal{SU}_k(A)=\SF_k(A)^\times$. Similarly, we have that (1)$\equiv$ (2).
  Also, the equivalent (1)$\equiv$ (5) was shown in Theorem~\ref{equivunit}.
  
 (4)$\equiv$ (6) By  Proposition~\ref{relationwithqnull}, $[f]_{\Ut_n(\Fq)}\in \SF_k(\Ut_n(\Fq))^\times$ if and only if $f+\Nulk{k}{\Fq}{\Ut_n(\Fq)}$ is a unit in $\Fq[x]/\Nulk{k}{\Fq}{\Ut_n(\Fq)}=A$ if and only if 
 $[f]_{A}\in \SF_k(A)^\times$ since $A\cong \SF_k(A)$ by Corollary~\ref{fullidealpro}. 
(6) $\Rightarrow$ (5) Let 
$[f]_{\Ut_n(\Fq)}\in \SF_k(\Ut_n(\Fq))^\times$. Then, there exists $g\in \Fq[x_1,\ldots,x_k]$ such that 
$[fg]_{\Ut_n(\Fq)}$ is the constant function $1$. So, we have that \[(fg)(r_1,\ldots,r_k)= f(r_1,\ldots,r_k)g(r_1,\ldots,r_k)=1\]
 for every $r_1,\ldots,r_k\in \Fq$. Thus, $[f]_{\Fq}\in \SF_k(\Fq)^\times$. But this implies that (5) since we have already shown  (5)$\equiv$ (1)$\equiv$ (2). (5) $\Rightarrow$ (6) Let $[f]_{\Ut_n(\Fq)}\in \mathcal{SU}_k(\Ut_n(\Fq))$. We show  that $[f]_{\Ut_n(\Fq)}\in \mathcal\SF_k(\Ut_n(\Fq))^\times$. Since $\mathcal\SF_k(\Ut_n(\Fq))$ is finite, it is enough to show that $[f]_{\Ut_n(\Fq)}$ is regular (i.e. not zerodivisor).
 Now, let $g\in \Fq[x_1,\ldots,x_k]$ such that 
$[fg]_{\Ut_n(\Fq)}=0$. We show that $[g]_{\Ut_n(\Fq)}=0$ or equivalently $g\in \Nulk{k}{\Fq}{\Ut_n(\Fq)}$.
Then, keeping the notation of the proof of Lemma~\ref{lem:hasse-power} with Theorem~\ref{thm:ut-all-n}, gives  
\[fg\in \Nulk{k}{\Fq}{\Ut_n(\Fq)}=\mathcal{I}^n=\bigcap_{\bold{a}\in\Fq^k}M_\bold{a}^{\,n}, \text{ where }M_\bold{a}=(x_1-a_1,\ldots,x_k- a_k).\] Thus,  $fg\in M_\bold{a}^{\,n}$ for every $\bold{a}\in\Fq^k$. But,  $M_\bold{a}^{\,n}$ is a primary ideal for every $\bold{a}\in\Fq^k$ since $M_\bold{a}$ is a maximal ideal (see~\cite[Proposition~4.2]{Attiah}). Now, we claim  that $g\in M_\bold{a}^{\,n}$ for every 
$\bold{a}\in\Fq^k$. Hence, $g\in \bigcap_{\bold{a}\in\Fq^k}M_\bold{a}^{\,n}=\Nulk{k}{\Fq}{\Ut_n(\Fq)}$,  and therefore $[f]_{\Ut_n(\Fq)}\in \mathcal\SF_k(\Ut_n(\Fq))^\times$. To prove the claim, assume to the contrary that $g\notin M_\bold{a}^{\,n}$ for some 
$\bold{a}=(a_1,\ldots,a_k)\in\Fq^k$. Then, since $ M_\bold{a}^{\,n}$ is primary, $f^l\in M_\bold{a}^{\,n} \subseteq M_\bold{a}$ for some $l\ge 1$.
Thus, $f\in M_\bold{a}$, and $f(a_1,\ldots,a_k)=0$ which contradicts the fact that $[f]_{\Ut_n(\Fq)}\in \SF_k(\Ut_n(\Fq))^\times$.
Thus, the equality $\mathcal{SU}_k(\Ut_n(\Fq))=\SF_k(\Ut_n(\Fq))^\times$ follows.

\end{proof}
In the light of Corollary~\ref{invertibleisunitval},  we can replace 
$\mathcal{SU}_k(\Ut_n(\Fq))$ in Theorem~\ref{uniratio} by 
$\SF_k(\Ut_n(\Fq))^\times$ to have the following result. 

\begin{theorem}\label{unitq}
     Let $n,k\ge 1$ and let $\Fq$ be a finite field.  Then \[ \frac{|\SF_k(\Ut_n(\Fq))^\times|}{|\SF_k(\Ut_n(\Fq))|}
= \frac{(q-1)^{q^k}}{q^{q^k}}.\]
\end{theorem}

\bibliographystyle{plain}
\bibliography{main}

\end{document}